\documentclass[11pt,a4paper]{article}
\usepackage[margin=26mm,top=23mm,bottom=24mm]{geometry}
\usepackage{mathtools,amssymb,amsthm}
\usepackage{xcolor}
\definecolor{inkblue}{RGB}{26,67,155}
\usepackage[unicode,hidelinks,pagebackref]{hyperref}
\usepackage[nameinlink,noabbrev]{cleveref}
\hypersetup{pdftitle={A counterexample for every noninteger exponent p greater than two}}
\DeclarePairedDelimiter{\norm}{\lVert}{\rVert}
\DeclareMathOperator{\tr}{tr}
\newtheorem{theorem}{Theorem}
\newtheorem{con}[theorem]{Conjecture}
\newtheorem{lemma}{Lemma}
\newtheorem*{claim}{Claim}

\theoremstyle{definition}
\newtheorem*{definition}{Definition}
\newtheorem*{rem}{Remark}
\theoremstyle{remark}
\newtheorem*{note}{Note}
\crefname{lemma}{Lemma}{Lemmas}
\crefname{sublemma}{Lemma}{Lemmas}
\crefname{auxlemma}{Lemma}{Lemmas}
\crefname{theorem}{Theorem}{Theorems}
\crefname{equation}{equation}{equations}
\numberwithin{equation}{section}

\newcommand{\affl}[3]{%
\noindent #1,
\textsc{#3}\\
Email: \texttt{#2}\\[1.5pt]
}
\renewcommand*{\backref}[1]{#1}
\renewcommand*{\backrefalt}[4]{%
  \ifcase#1\relax\or (\backref{#2})%
  \else (\backref{#2})\fi}
\title{$p$-energy lower bounds for vector chromatic numbers - Part II}
\author{Clive Elphick, Abhay Jayarajan and M. Rajesh Kannan  }
\date{}
\begin{document}
\maketitle
\vspace{-2.4em}

\begin{abstract} 
Let $G$ be a simple graph on $n$ vertices and let $\mathcal{E}^+_p(G)$ and $\mathcal{E}^-_p(G)$ denote the positive and negative $p$-energy of $G$ respectively. Elphick, Jayarajan and Kannan proved that for $p \ge 2$:
\[
\chi_{sv}(G) \ge 1 +\max\left \{ \frac{\mathcal{E}_p^+(G)}{\mathcal{E}_p^-(G)}, \frac{\mathcal{E}_p^-(G)}{\mathcal{E}_p^+(G)} \right \}^{\frac{1}{p - 1}},
\]
where $\chi_{sv}(G)$ denotes the strict vector chromatic number. They proved the analogous bound for the vector chromatic number, $\chi_v(G)$, for all integers $p \ge 2$ and real $p \ge n - 1$. 

In this companion paper,
we provide, for each fixed noninteger $p>2$, construction for a finite simple
graph $H$ for which the bound for $\chi_v(H)$ fails.
Its order $n=|V(H)|$ depends on $p$ and satisfies $n>p+1$.
Together, the two papers show that, for a fixed real $p\geq 2$,
the bound conjectured by Elphick, Tang and Zhang holds for
every graph with at least one edge if and only if $p$ is an
integer.
\end{abstract}



\section{Introduction}

Let $G$ be a finite simple graph on $n$ vertices with at least one edge. Let $A(G)$ be its unweighted adjacency matrix and let $\lambda_1\geq\cdots\geq\lambda_n$ be the eigenvalues of $A(G)$. For $p>0$, the positive and negative $p$-energies of $G$ are defined by
\begin{equation*}
    \mathcal{E}_p^+(G)=\sum_{\lambda_i>0}\lambda_i^p
    \qquad\text{and}\qquad
    \mathcal{E}_p^-(G)=\sum_{\lambda_i<0}|\lambda_i|^p,
\end{equation*}
respectively. Their sum is the total $p$-energy of $G$. For $p=1$, this sum is the energy of $G$ (see \cite{Gutman2001} for a comprehensive survey), and for $p=2$, the two sums are the positive and negative square energies of $G$, respectively.

Karger, Motwani and Sudan~\cite{KargerMotwaniSudan1998} introduced vector
colorings and strict vector colorings in their work on
semidefinite relaxations of graph coloring. For a real number $t\geq 2$, a \emph{vector $t$-coloring} of $G$ assigns a real unit vector $v_x$ to each vertex $x$ of $G$ such that
\begin{equation*}
    \langle v_x,v_y\rangle\leq -\frac{1}{t-1}
    \qquad\text{for every }xy\in E(G).
\end{equation*}
If equality holds for every edge, the coloring is called a \emph{strict vector $t$-coloring}. The vector chromatic number $\chi_v(G)$ and the strict vector chromatic number $\chi_{sv}(G)$ are the least values of $t$ for which $G$ admits a vector $t$-coloring and a strict vector $t$-coloring, respectively. Thus $\chi_v(G)\leq\chi_{sv}(G)$. Let $\vartheta$ denote the Lov\'asz theta function
\cite{Lovasz1979} and $\vartheta'$ its variant due to
Schrijver~\cite{Schrijver1979}.
By~\cite[Section~2]{WocjanElphickAnek2023}, we have
\begin{equation*}
    \omega(G)
    \leq \chi_v(G)
    =\vartheta'(\overline{G})
    \leq\vartheta(\overline{G})
    =\chi_{sv}(G)
    \leq\chi(G),
\end{equation*}
where $\omega(G)$ and $\chi(G)$ denote the clique number
and the chromatic number of $G$, respectively.

Elphick, Tang and Zhang~\cite[Theorem~1.8]{2025ElphickTangZhang} obtained a lower bound on the projective rank $\xi_f(G)$, and hence on the fractional chromatic number $\chi_f(G)$, in terms of the positive and negative $p$-energies of $G$. Since $\chi_v(G)\leq\xi_f(G)$, they asked whether the same bound holds for $\chi_v(G)$. For $p\geq 2$, they proposed the following conjecture~\cite[Conjecture~6.3]{2025ElphickTangZhang}.

\begin{con}\label{con:chi_v}
For every real $p\geq 2$ and every finite simple graph $G$ with at least one edge,
\begin{equation*}
    \chi_v(G)\geq 1+
    \max\left\{
        \frac{\mathcal{E}_p^+(G)}{\mathcal{E}_p^-(G)},
        \frac{\mathcal{E}_p^-(G)}{\mathcal{E}_p^+(G)}
    \right\}^{\frac{1}{p-1}}.
\end{equation*}
\end{con}

Coutinho, Spier and Zhang \cite[Theorem~1]{coutinho2024conicprogrammingunderstandsums}
proved the case \(p=2\) of this conjecture. For a fixed graph $G$, the right-hand side of Conjecture~\ref{con:chi_v} tends to $1+\lambda_1/|\lambda_n|$ as $p\to\infty$. This is Hoffman's bound, which Galtman~\cite{Galtman2000} and Bilu~\cite{Bilu2006} proved to be a lower bound for $\chi_v(G)$.

In the companion manuscript (Part~I)~\cite[Theorem~2.2]{2026ElphickJayarajanKannan}, we proved the analogous bound for $\chi_{sv}(G)$ for every real $p\geq 2$. For the vector chromatic number, we proved in~\cite[Theorem~3.1]{2026ElphickJayarajanKannan} that every graph $G$ of order $n\geq 3$ with at least one edge
satisfies the inequality in Conjecture~\ref{con:chi_v} for all 
\begin{equation*}
    p\in\{2,3,\ldots\}\cup[n-1,\infty).
\end{equation*}
For $n=2$, the only graph under consideration is $K_2$, for which equality holds for every $p\geq 2$.

For a fixed order $n$, the only possible exceptions are therefore the noninteger exponents in $(2,n-1)$. In this paper we fix the exponent $p$ and allow the order of the graph to vary. We show that every noninteger $p>2$ admits a counterexample.

\begin{theorem}\label{thm:partII}
For each fixed noninteger $p>2$, there exists a finite simple graph $H$ with at least one edge such that
\begin{equation}\label{eq:partII}
    \mathcal{E}_p^+(H)>
    \bigl(\chi_v(H)-1\bigr)^{p-1}\mathcal{E}_p^-(H).
\end{equation}
\end{theorem}

The graph $H$ may depend on $p$, and its order $n_p$ necessarily satisfies $n_p>p+1$. Combining Theorem~\ref{thm:partII} with the results of Part~I, we obtain the following characterisation. \emph{For a fixed real $p\geq 2$, the inequality in Conjecture~\ref{con:chi_v} holds for every finite simple graph with at least one edge if and only if $p$ is an integer.}

For the graph $H$ in Theorem~\ref{thm:partII}, the distinction between the two vector chromatic numbers can be seen directly. By~\eqref{eq:partII} and~\cite[Theorem~2.2]{2026ElphickJayarajanKannan},
\begin{equation*}
    \chi_v(H)
    < 1+\left(\frac{\mathcal{E}_p^+(H)}
                    {\mathcal{E}_p^-(H)}\right)^{\frac{1}{p-1}}
    \leq \chi_{sv}(H).
\end{equation*}

Our construction uses real symmetric matrices that need not be adjacency matrices. Let $X$ be such a matrix with orthonormal eigenvectors $u_1,\ldots,u_b$ and corresponding eigenvalues $\mu_1,\ldots,\mu_b$. Its positive and negative spectral parts are given by
\begin{equation*}
    X_+=\sum_{\mu_j>0}\mu_j u_j u_j^{\mathsf T}
    \qquad\text{and}\qquad
    X_-=\sum_{\mu_j<0}|\mu_j| u_j u_j^{\mathsf T}.
\end{equation*}
Thus $X=X_+-X_-$. For $p>0$, we write
\begin{equation*}
    \mathcal{E}_p^\pm(X)=\operatorname{tr}\bigl((X_\pm)^p\bigr),
\end{equation*}
where the powers are defined spectrally. In particular,
$\mathcal{E}_p^\pm(G)=\mathcal{E}_p^\pm(A(G))$.

The proof of Theorem~\ref{thm:partII} proceeds in three stages. In Section~\ref{sec:signed-cube}, we construct a signed matrix $F$ indexed by the even-weight binary words of a fixed length. For a suitable constant $c>1$, we show that
\begin{equation*}
    \chi_v(\operatorname{supp}F)\leq 1+c
    \qquad\text{and}\qquad
    \mathcal{E}_p^+(F)>c^{p-1}\mathcal{E}_p^-(F),
\end{equation*}
where $\operatorname{supp}F$ is the graph in which distinct vertices $x$ and $y$ are adjacent precisely when $F_{xy}\neq 0$. The energies here are those of $F$, which need not be the adjacency matrix of its support graph.

In Section~\ref{sec:removing-negative-entries}, we use the fact that $p$ is not an integer to construct two positive definite matrices $B$ and $C$ such that
\begin{equation*}
    0\leq B\leq C \quad\text{entrywise}
    \qquad\text{and}\qquad
    \|C\|_p<\|B\|_p,
\end{equation*}
where $\|\cdot\|_p$ denotes the Schatten $p$-norm. Using tensor powers of $B$ and $C$, we obtain an entrywise nonnegative symmetric matrix with zero diagonal for which both inequalities established in Section~\ref{sec:signed-cube} continue to hold with the same $c$.

In Section~\ref{sec:unweighted-realization}, we replace each vertex of the support graph by an independent set of size $L$. After rescaling the matrix, we use its entries as the probabilities of edges between these sets. A trace estimate shows that, for all sufficiently large $L$, some realisation of the resulting random graph satisfies~\eqref{eq:partII}. In Section~\ref{sec:conclusion}, we verify that this graph violates Conjecture~\ref{con:chi_v} and relate its order to the range of exponents established in Part~I.

\section{A signed matrix on the even binary cube}\label{sec:signed-cube}
Fix a noninteger $p>2$ and fix an integer $k>\frac{p+2}{2(p-2)}$, and let $d\to\infty$ through odd integers. Write $[d]=\{1,\ldots,d\}$. Let
\begin{equation*}
  V=\left\{x\in\{0,1\}^{d}:\sum_{j=1}^{d}x_j\text{ is even}\right\}.
\end{equation*}
For a binary word $x$, its Hamming weight $\operatorname{wt}(x)$ is its number of ones. The Hamming distance $\operatorname{dist}(x,y)$ counts coordinates in which $x$ and $y$ differ. The set $V$ is a group under coordinatewise addition $\oplus$ modulo $2$. Clearly $|V|=2^{d-1}$, for we may choose the first $d-1$ bits freely, and the last bit then has exactly one possible value. Then $\operatorname{dist}(x,y)=\operatorname{wt}(x\oplus y)$.

For $0\le i\le k$, choose $s_i$ to be the nearest even integer to $d/2+(i+1)\sqrt d$, choosing the smaller even integer in case of a tie.

\begin{lemma}\label{lem:node-spacing}
For every odd \(d\ge4(k+1)^2+5\),
\[
  \frac d2<s_0<s_1<\cdots<s_k<d.
\]
Moreover, \(s_j-s_i\ge\sqrt d/2\) whenever \(0\le i<j\le k\).
\end{lemma}

\begin{proof}
By the choice of the nearest even integers, write
\begin{equation}\label{eq:rounding} 
  s_i=\frac d2+(i+1)\sqrt d+e_i,
  \qquad |e_i|\le1.
\end{equation}
For \(i<j\), since \(d\ge16\),
\begin{equation}\label{eq:spacing}
  s_j-s_i=(j-i)\sqrt d+e_j-e_i
  \ge (j-i)\sqrt d-2
  \ge \frac{\sqrt d}{2}.
\end{equation}
Also \(s_0\ge d/2+\sqrt d-1>d/2\).
Since \(d\ge4(k+1)^2+5\),
\[
  (d-2)^2-4(k+1)^2d=d(d-4(k+1)^2-4)+4>0.
\]
Thus \(d-2>2(k+1)\sqrt d\), and consequently
\(s_k\le d/2+(k+1)\sqrt d+1<d\).
\end{proof}
For an even integer $0 < s\le d$, let $P_s$ have rows and columns indexed by $V$, with
\begin{equation*}
 (P_s)_{xy}=
 \begin{cases}
  \displaystyle\frac{1}{\binom ds},&\operatorname{dist}(x,y)=s,\\[4pt]
  0,&\operatorname{dist}(x,y)\ne s.
 \end{cases}
\end{equation*}

If $A_s$ is the adjacency matrix of the graph joining words at distance $s$, then
\begin{equation*}
 P_s=\frac{A_s}{\binom ds}.
\end{equation*}
Clearly $P_s$ is symmetric.

Let $Y\sim\operatorname{Bin}(d,1/2)$. Thus
\begin{equation*}
 \Pr(Y=y)=\frac{1}{2^d}\binom dy,\qquad y=0,1,\ldots,d.
\end{equation*}
For $i=0,\ldots,k$, define
\begin{equation*}
 L_i(y)=\prod_{\substack{0\le h\le k\\h\ne i}}\frac{y-s_h}{s_i-s_h}.
\end{equation*}
Clearly $L_i$ is a polynomial of degree $k$, with
\begin{equation*}
 L_i(s_j)=
 \begin{cases}
 1,&j=i,\\
 0,&j\ne i.
 \end{cases}
\end{equation*}
Thus the polynomials $L_i$ are the Lagrange interpolation polynomials associated with the selected distances.

Also define $w_i=\mathbb E[L_i(Y)]$. Then
\begin{align*}
 w_i
 &=\sum_{y=0}^{d} L_i(y)\Pr(Y=y)\\
 &=\frac{1}{2^d}\sum_{y=0}^{d}\binom dy
     \prod_{\substack{0\le h\le k\\h\ne i}}\frac{y-s_h}{s_i-s_h}.
\end{align*}
Finally, let
\begin{equation*}
 F=\sum_{i=0}^{k} w_i P_{s_i}.
\end{equation*}
Then $F$ is a $2^{d-1}\times 2^{d-1}$ real symmetric matrix. Note that
\begin{equation*}
 F_{xy}=
 \begin{cases}
  \displaystyle\frac{w_i}{\binom{d}{s_i}},&
       \operatorname{dist}(x,y)=s_i\text{ for some }i,\\[5pt]
  0,&\operatorname{dist}(x,y)\notin\{s_0,\ldots,s_k\}.
 \end{cases}
\end{equation*}
Since $s_i>0$ for every $i$, we have $F_{xx}=0$ for all $x\in V$. The nonzero entries of $F$ occur precisely at the distances $s_i$ for which $w_i\ne0$. 

For every polynomial $f$ of degree at most $k$, Lagrange interpolation gives $f(y)=\sum_{i=0}^k f(s_i)L_i(y)$.
Taking expectations at $y=Y$ yields
\begin{equation}\label{eq:exp_f(Y)}
  \sum_{i=0}^k w_i f(s_i)=\mathbb E[f(Y)]
  \qquad(\deg f\le k).
\end{equation}
In particular, $\sum_{i=0}^k w_i=1$.

\begin{definition} 
For a nonnegative function $g(d)$, the notation $f(d)=O_k(g(d))$ means that $|f(d)|\le C_k g(d)$ for all sufficiently large $d$, where $C_k$ is independent of $d$ and may depend on $k$. A bound uniform in $i$ uses one $C_k$ and one threshold for all the indicated $i$. For nonnegative $f$, $f=\Omega_k(g)$ means $g=O_k(f)$, and $f=\Theta_k(g)$ means both bounds hold. We write $f=o(g)$ if $f(d)/g(d)\to0$.
\end{definition}

\begin{lemma}\label{lem:interpolation-weights}
$w_i=O_k(1)$ for $0\le i\le k$.
\end{lemma}
\begin{proof}
Define $\widetilde{Y}=(Y-d/2)/\sqrt d$. Then $Y=d/2+\sqrt d\,\widetilde{Y}$. Using \cref{eq:rounding}, we have
\begin{align*}
Y-s_h
  &=\frac d2+\sqrt d\,\widetilde{Y}-\frac d2-(h+1)\sqrt d-e_h   \\
  &=\bigl(\widetilde{Y}-(h+1)\bigr)\sqrt d-e_h.   
\end{align*}
Since $h\le k$ and $d\ge1$,

\begin{align}
 |Y-s_h|
 &\le\big|\sqrt d\,(\widetilde{Y}-(h+1))\big|+|e_h|   \notag \\
 &\le\sqrt d\,(|\widetilde{Y}|+h+1)+1   \notag \\
 &\le\sqrt d\,(|\widetilde{Y}|+k+1)+\sqrt d   \notag \\
 &=\sqrt d\,(|\widetilde{Y}|+k+2).  \label{eq:L_num} 
\end{align}
Using \cref{eq:spacing,eq:L_num}, for $h\ne i$ we obtain
\begin{equation*}
 \left|\frac{Y-s_h}{s_i-s_h}\right|
 \le\frac{2\sqrt d\,(|\widetilde{Y}|+k+2)}{\sqrt d}
 =2(|\widetilde{Y}|+k+2).
\end{equation*}
Therefore
\begin{align}
 |L_i(Y)|
 &=\left|\prod_{\substack{0\le h\le k\\h\ne i}}
      \frac{Y-s_h}{s_i-s_h}\right|
 =\prod_{\substack{0\le h\le k\\h\ne i}}
      \left|\frac{Y-s_h}{s_i-s_h}\right|   \notag \\
 &\le 2^k(|\widetilde{Y}|+k+2)^k  \notag \\
 &\le 2^k\bigl(|\widetilde{Y}|(k+2)+(k+2)\bigr)^k   \notag \\
 &=\bigl(2(k+2)\bigr)^k(1+|\widetilde{Y}|)^k.  \label{eq:lagrange-bound} 
\end{align}
We can write $Y=X_1+\cdots+X_d$, where the $X_j$ are independent and identically distributed, with $X_j\sim\operatorname{Bin}(1,1/2)$.

Set $\varepsilon_j=2X_j-1$. Since the random variables $X_j$'s are independent, $\varepsilon_j$'s are independent, and
\begin{equation*}
 \mathbb E[\varepsilon_j]=1\cdot\frac12-1\cdot\frac12=0.
\end{equation*}
Also note that
\begin{align*}
 \widetilde{Y}
 &=\frac{Y-d/2}{\sqrt d}
  =\frac{\sum_{j=1}^{d}X_j-d/2}{\sqrt d}   \\
 &=\frac{\tfrac12\sum_{j=1}^{d}(\varepsilon_j+1)-d/2}{\sqrt d}
  =\frac{1}{2\sqrt d}\sum_{j=1}^{d}\varepsilon_j.    
\end{align*}
Consequently for a positive integer $r$,
\begin{align*}
 \widetilde{Y}^{2r}
 &=\frac{1}{2^{2r}d^r}
     \left(\sum_{j=1}^{d}\varepsilon_j\right)^{2r}   \\
 &=\frac{1}{2^{2r}d^r}\sum_{j_1,\ldots,j_{2r}=1}^{d}
     \varepsilon_{j_1}\cdots\varepsilon_{j_{2r}}.   
\end{align*}
Therefore
\begin{equation*}
 \mathbb E[\widetilde{Y}^{2r}]
 =\frac{1}{2^{2r}d^r}\sum_{j_1,\ldots,j_{2r}=1}^{d}
      \mathbb E[\varepsilon_{j_1}\cdots\varepsilon_{j_{2r}}].
\end{equation*}
If an index $a$ occurs exactly once in the tuple $(j_1,\ldots,j_{2r})$, independence gives
\begin{equation*}
 \mathbb E\left[\varepsilon_a\prod_{\ell:\,j_\ell\ne a}
     \varepsilon_{j_\ell}\right]
 =\mathbb E[\varepsilon_a]\,
   \mathbb E\left[\prod_{\ell:\,j_\ell\ne a}\varepsilon_{j_\ell}\right]=0.
\end{equation*}
Therefore, if $\mathbb E[\varepsilon_{j_1}\cdots\varepsilon_{j_{2r}}]\ne0$, every index occurs at least twice. There are $2r$ positions, so such a term uses at most $r$ distinct indices.

We count these possibly nonzero terms. Choosing $\ell\le r$ distinct indices, then assigning one of these indices to each of the $2r$ positions, gives the following upper bound for the number of terms with nonzero expectation:
\begin{align*}
 \sum_{\ell=1}^{r}\binom d\ell\ell^{2r}
 &\le\sum_{\ell=1}^{r} d^\ell r^{2r}
 &&\left(\binom d\ell\le d^\ell,\ \ell\le r\right)    \\
 &\le\sum_{\ell=1}^{r} d^r r^{2r}
 &&(\ell\le r,\ d\ge1)   \\
 &=d^r r^{2r+1}.   
\end{align*}

Clearly,
\begin{equation*}
 \left|\mathbb E[\varepsilon_{j_1}\cdots\varepsilon_{j_{2r}}]\right|
 \le\mathbb E\left[\left|\varepsilon_{j_1}\cdots\varepsilon_{j_{2r}}\right|\right]
 =\mathbb E[1]=1,
\end{equation*}
since each $\varepsilon_j$ takes values in $\{-1,1\}$
and hence the product has absolute value one. Furthermore, $\widetilde{Y}^{2r}$ takes nonnegative values.

Thus
\begin{equation*}
 0\le\mathbb E[\widetilde{Y}^{2r}]\le
 \frac{d^r r^{2r+1}}{2^{2r}d^r}=\frac{r^{2r+1}}{2^{2r}}.
\end{equation*}
In particular, $\mathbb E[\widetilde{Y}^{2r}]=O_r(1)$.

\begin{claim}\label{lem:shifted-power}
If $2r\ge k$ and $x\ge0$, then
\begin{equation*}
 (1+x)^k\le 2^k(1+x^{2r}).
\end{equation*}
\end{claim}
\begin{proof}
For $0\le x\le1$,
\begin{equation*}
 (1+x)^k\le 2^k.
\end{equation*}
For $x\ge1$,
\begin{equation*}
 (1+x)^k=x^k\left(1+\frac1x\right)^k
 \le2^kx^k\le2^kx^{2r}.
\end{equation*}
Therefore $(1+x)^k\le 2^k+2^kx^{2r}=2^k(1+x^{2r})$.
\end{proof}
Choosing $r=k$, we get
\begin{align}
 \mathbb E[(1+|\widetilde{Y}|)^k]
 &\le\mathbb E\bigl[2^k(1+|\widetilde{Y}|^{2k})\bigr]  \notag\\
 &=2^k\bigl(1+\mathbb E[|\widetilde{Y}|^{2k}]\bigr)  \notag \\
 &\le 2^k\left(1+\frac{k^{2k+1}}{2^{2k}}\right)
  =:C_k=O_k(1). \label{eq:exp_1+modZ}
\end{align}
Using the earlier estimate for $L_i(Y)$ in \cref{eq:lagrange-bound}, we obtain
\begin{align*}
 |w_i|=\big|\mathbb E[L_i(Y)]\big|
 &\le\mathbb E[|L_i(Y)|]    \\
 &\le\mathbb E\bigl[(2(k+2))^k(1+|\widetilde{Y}|)^k\bigr]   \\
 &=[2(k+2)]^k\mathbb E[(1+|\widetilde{Y}|)^k]     \\
 &\le [2(k+2)]^k C_k=O_k(1)\qquad(i=0,\ldots,k).
\end{align*}
\end{proof}

A real character of $V$ is a function $\chi:V\to\{1,-1\}$ satisfying $\chi(x\oplus y)=\chi(x)\chi(y)$. Let $J\subseteq\{1,\ldots,d\}$ and put $j=|J|$. For $x=(x_1,\ldots,x_d)\in V$, define
\begin{equation*}
 \chi_J(x)=(-1)^{\sum_{h\in J}x_h}.
\end{equation*}
Let $\chi_J=(\chi_J(x))_{x\in V}\in\mathbb R^{|V|}$.
For $0\le j\le d$, define the polynomial
\begin{equation*}
  q_j(t)=\sum_{a=0}^j(-2)^a\binom ja\frac{(t)_a}{(d)_a},
  \qquad t\in\mathbb R,
\end{equation*}
where $(t)_0=1$ and
$(t)_a=t(t-1)\cdots(t-a+1)$ for $a\ge1$.
\begin{lemma}\label{lem:P_s-eigenvalues}
Let $s$ be an even integer with $0 < s \leq d$. Then $\chi_J$ is an eigenvector of $P_s$ with eigenvalue $ q_j(s)$ where $j= \vert J \vert$.
\end{lemma}
\begin{proof}
Let $s$ be even with $0 < s \leq d$. Choose an $s$-element subset $U\subseteq\{1,\ldots,d\}$ uniformly and flip the coordinates of $x\in V$ in $U$. Denote the resulting word by $x^U$. Since $s$ is even, $x^U\in V$.

The coordinate $\chi_J(x)$ depends only on the positions corresponding to $J$. If applying $U$ changes a coordinate of $x$ in $J$, the sign of $\chi_J(x)$ reverses once. This happens $|J\cap U|$ times. Therefore
\begin{equation}
 \chi_J(x^U)=\chi_J(x)(-1)^{|J\cap U|}.
 \label{eq:character-flip} 
\end{equation}
Using \eqref{eq:character-flip},
\begin{align*}
 (P_s\chi_J)(x)
 &=\sum_{\substack{U\subseteq[d]\\|U|=s}}\frac{1}{\binom ds}\chi_J(x^U)   \\
 &=\chi_J(x)\,
   \underbrace{\frac1{\binom ds}\sum_{\substack{U\subseteq[d]\\|U|=s}}
       (-1)^{|J\cap U|}}_{\gamma_J(s)}. 
\end{align*}
Note that the number $\gamma_J(s)$ is independent of $x$ and depends on $J$ only through $j=|J|$. That is, if $|J|=|J'|=j$, then
\begin{equation}
 \frac1{\binom ds}\sum_{\substack{U\subseteq[d]\\ |U|=s}}(-1)^{|J\cap U|}
 =\frac1{\binom ds}\sum_{\substack{U\subseteq[d]\\ |U|=s}}(-1)^{|J'\cap U|}.
 \label{eq:invariance-relabeling}
\end{equation}
This follows by relabelling the coordinates so that the coordinates in $J$ are mapped to those in $J'$.

For each $h\in J$, let $I_h=\mathbf 1_{\{h\in U\}}$, that is,
\begin{equation*}
 I_h=\begin{cases}1,&h\in U,\\0,&h\notin U.\end{cases}
\end{equation*}
Thus the factor $1-2I_h$ equals $-1$ if $h$ is flipped, and $+1$ otherwise. There is one factor of $-1$ for each flipped coordinate of $J$. Hence
\begin{equation}
 (-1)^{|J\cap U|}=\prod_{h\in J}(1-2I_h).
 \label{eq:indicator-product}
\end{equation}

\begin{claim}\label{lem:average-as-expectation}
$\gamma_J(s)=\mathbb E[(-1)^{|J\cap U|}]$.
\end{claim}

\begin{proof}
Take the sample space and probabilities given by
\begin{equation*}
 \Omega_s=\{T\subseteq[d]:|T|=s\},\qquad
 \Pr(U=T)=\frac1{\binom ds}\quad(T\in\Omega_s).
\end{equation*}
Choose the random variable $X=(-1)^{|J\cap U|}$. Then $X$ equals $1$ if $U$ contains an even number of coordinates from $J$, and $-1$ if it contains an odd number of coordinates from $J$. Thus
\begin{equation*}
 \mathbb E[X]=\sum_{T\in\Omega_s}\Pr(U=T)X(T).
\end{equation*}

Consequently,
\begin{equation*}
  \mathbb E[X]
  =\frac{1}{\binom ds}\sum_{T\in\Omega_s}(-1)^{|J\cap T|}
  =\gamma_J(s).
\end{equation*}
\end{proof}

Using \eqref{eq:indicator-product}, we can write
\begin{equation}
  \gamma_J(s)=\mathbb E\!\left[\prod_{h\in J}(1-2I_h)\right].
  \label{eq:q_j_alt} 
\end{equation}

Each term in the expansion of $\prod_{h\in J}(1-2I_h)$ corresponds to
exactly one subset $A\subseteq J$. Its contribution is
\begin{equation*}
  \prod_{h\in A}(-2I_h)=(-2)^{|A|}\prod_{h\in A}I_h.
\end{equation*}

For fixed $A$, the product $\prod_{h\in A}I_h$ equals one precisely when
every $h\in A$ belongs to $U$. Hence
\begin{equation*}
 \prod_{h\in A}I_h=\mathbf 1_{\{A\subseteq U\}}.
\end{equation*}
This also holds when $A=\varnothing$. Therefore \eqref{eq:q_j_alt} becomes
\begin{align*}
 \gamma_J(s)
 &=\mathbb E\!\left[\sum_{A\subseteq J}(-2)^{|A|}
                       \mathbf 1_{\{A\subseteq U\}}\right] \\
 &=\sum_{A\subseteq J}(-2)^{|A|}\mathbb E\bigl[\mathbf 1_{\{A\subseteq U\}}\bigr]
 =\sum_{A\subseteq J}(-2)^{|A|}\Pr(A\subseteq U).
\end{align*}
Now fix $A$ with $|A|=a$. If $s\ge a$, an $s$-element set $U$ containing
$A$ is formed by choosing the remaining $s-a$ elements from the $d-a$
positions outside $A$. Thus
\begin{align*}
 \Pr(A\subseteq U)
 &=\frac{\binom{d-a}{s-a}}{\binom ds}
 =\frac{(d-a)!\,s!\,(d-s)!}{(s-a)!\,(d-s)!\,d!} \\
 &=\frac{s!}{(s-a)!}\frac{(d-a)!}{d!}
 =\frac{(s)_a}{(d)_a}.
\end{align*}
If $s<a$, the probability is zero and the same formula holds because $(s)_a$
contains a zero factor. There are $\binom ja$ subsets $A\subseteq J$ of size
$a$. Grouping them by size gives

\begin{equation*}
\gamma_J(s)
=\sum_{a=0}^{j}(-2)^a\binom{j}{a}
\frac{(s)_a}{(d)_a}
=q_j(s).
\end{equation*}
The last equality follows from the definition of $q_j$.
Substituting this identity into the expression for
$(P_s\chi_J)(x)$ gives
$P_s\chi_J=q_j(s)\chi_J$.
\end{proof}

\begin{rem}
The restriction to even $s$ is needed for the action of $P_s$
on $V$. The equivalence of $\gamma_J(s)$ and $q_j(s)$ is valid for
every integer $0\leq s\leq d$. Thus, for $J\subseteq[d]$
with $|J|=j$,
\begin{equation*}
q_j(s)=\frac{1}{\binom{d}{s}}
\sum_{\substack{U\subseteq[d]\\ |U|=s}}
(-1)^{|J\cap U|}.
\end{equation*}
\end{rem}

\begin{lemma}\label{lem:mean-character}
For $Y\sim\operatorname{Bin}(d,1/2)$ and $0\le j\le d$,
\begin{equation}
 \mathbb E[q_j(Y)]=
 \begin{cases}1,&j=0,\\0,&1\le j\le d.\end{cases}
 \label{eq:q_j_exp}
\end{equation}
\end{lemma}
\begin{proof}
Fix $J\subseteq[d]$ with $|J|=j$. Using the binomial distribution of $Y$ and the equivalent expression for $q_j$ established in the proof of \Cref{lem:P_s-eigenvalues}
and valid for every integer $0\leq s\leq d$ by the preceding
remark, we obtain
\begin{align*}
 \mathbb E[q_j(Y)]
 &=\sum_{s=0}^d\Pr(Y=s)q_j(s)\\
 &=\sum_{s=0}^d\frac{\binom ds}{2^d}\frac{1}{\binom ds}
    \sum_{\substack{U\subseteq[d]\\|U|=s}}(-1)^{|J\cap U|}\\
 &=\frac1{2^d}\sum_{s=0}^d
    \sum_{\substack{U\subseteq[d]\\|U|=s}}(-1)^{|J\cap U|}
 =\frac1{2^d}\sum_{U\subseteq[d]}(-1)^{|J\cap U|}.
\end{align*}
Suppose $j\ge1$ and choose one coordinate $h\in J$. Pair every subset
$T$ that omits $h$ with $T\cup\{h\}$. Since $h\in J$,
\begin{equation*}
 |J\cap(T\cup\{h\})|=|J\cap T|+1.
\end{equation*}
The two subsets therefore contribute opposite signs. Every subset of $\{1,2, \dots, d\}$
belongs to exactly one such pair, so the sum is zero. If $J=\varnothing$,
every sign is $+1$. This gives \eqref{eq:q_j_exp}.
\end{proof}

\begin{lemma}\label{lem:character-duplicates}
Characters indexed by a set and its complement agree on $V$, and these
are the only duplications.
\end{lemma}
\begin{proof}
For $x\in V$, $\sum_{h=1}^d x_h$ is even. Thus, if
$\sum_{h\in J}x_h$ is odd, then $\sum_{h\in J^c}x_h$ is odd, and if
$\sum_{h\in J}x_h$ is even, then $\sum_{h\in J^c}x_h$ is even.
It follows that, for all $x\in V$,
\begin{equation*}
 (-1)^{\sum_{h\in J}x_h}=(-1)^{\sum_{h\in J^c}x_h},
 \qquad \chi_J(x)=\chi_{J^c}(x).
\end{equation*}
Conversely, suppose $J,K\subseteq[d]$ and let $D=J\mathbin{\triangle}K$.
Then
\begin{equation*}
 \chi_J(x)\chi_K(x)
 =(-1)^{\sum_{h\in D}x_h}(-1)^{2\sum_{h\in J\cap K}x_h}
 =(-1)^{\sum_{h\in D}x_h}.
\end{equation*}
If $D\ne\varnothing$ and $D\ne[d]$, there exist $a\in D$ and $b\notin D$.
Let $x$ be the word whose only ones occur at $a$ and $b$. Then
$\operatorname{wt}(x)=2$, so $x\in V$, and
$\chi_J(x)\chi_K(x)=(-1)^1=-1$. Thus $\chi_J(x)\ne\chi_K(x)$.
Hence $\chi_J=\chi_K$ on $V$ implies $D=\varnothing$ or $D=[d]$, that is,
$J=K$ or $J=K^c$.
\end{proof}

For the remainder of this section, write $d=2\nu+1$. Then $|J|+|J^c|=2\nu+1$, so exactly one of the two sets has
size at most $\nu$. Keeping the smaller set gives exactly one representative
of each complementary pair. For each $j=0,\ldots,\nu$, there are $\binom dj$
sets of size $j$. The resulting
\begin{equation*}
 \sum_{j=0}^\nu\binom dj
 =\sum_{j=0}^{(d-1)/2}\binom dj=2^{d-1}
\end{equation*}
vectors are distinct. Distinct characters of a finite Abelian group are
orthogonal. In this case, to see the cancellation directly,
take two distinct representatives $J,K$. As in the proof of
\Cref{lem:character-duplicates}, there is a weight-two word $z\in V$
with $\chi_J(z)\chi_K(z)=-1$. Translation $x\mapsto x \oplus z$ permutes $V$,
so the character identities give
\begin{equation*}
 \sum_{x\in V}\chi_J(x)\chi_K(x)
 =\sum_{x\in V}\chi_J(x \oplus z)\chi_K(x\oplus z)
 =-\sum_{x\in V}\chi_J(x)\chi_K(x)=0.
\end{equation*}
Each character has entries $\pm1$, hence is nonzero. There are
$2^{d-1}=|V|$ pairwise orthogonal vectors, so they form a basis of
$\mathbb R^{|V|}$.

Thus $m_j=\binom dj$ is the number of basis vectors at level $j$. Fix $J$
with $j=|J|$. By \Cref{lem:P_s-eigenvalues},
\begin{equation*}
 P_{s_i}\chi_J=q_j(s_i)\chi_J\qquad(0\le i\le k).
\end{equation*}
Then
\begin{align*}
 F\chi_J
 &=\left(\sum_{i=0}^k w_iP_{s_i}\right)\chi_J
 =\sum_{i=0}^k w_i(P_{s_i}\chi_J)   \\
 &=\left(\sum_{i=0}^k w_iq_j(s_i)\right)\chi_J.   
\end{align*}
Here $\lambda_j=\left(\sum_{i=0}^k w_iq_j(s_i)\right)$ is the eigenvalue of $F$ at level $j$ with corresponding
eigenvectors $\chi_J$. As observed in \eqref{eq:invariance-relabeling}, it depends
only on $j$.

Since $d\ge2k+1$ we have $k\le(d-1)/2$, so every $j\in\{1,\ldots,k\}$ is a character level. Fix $j$ with
$1\le j\le k$. Recall that $q_j$ is a polynomial of degree at most
$j\le k$. Using \cref{eq:exp_f(Y)} and then \cref{lem:mean-character}
gives
\begin{equation*}
 \lambda_j=\sum_{i=0}^k w_iq_j(s_i)=\mathbb E[q_j(Y)]=0.
\end{equation*}
Again using \Cref{lem:mean-character}, we obtain
$\lambda_0=\mathbb E[q_0(Y)]=1$.

Now compute $\tr(F^2)$. Since $F$ is symmetric,
$\tr(F^2)=\sum_{x,y\in V}F_{xy}^2$. Fix $x$ and $i$. From the definition
of $F$, if $\operatorname{dist}(x,y)=s_i$, then
$F_{xy}=w_i/\binom d{s_i}$. There are $\binom d{s_i}$ such words $y$.
Consequently,
\begin{equation*}
 \sum_{\substack{y\in V\\\operatorname{dist}(x,y)=s_i}}F_{xy}^2
 =\binom d{s_i}\frac{w_i^2}{\binom d{s_i}^{\!2}}
 =\frac{w_i^2}{\binom d{s_i}}.
\end{equation*}

The same argument holds for every $i$. Therefore
\begin{equation}
 \sum_{y\in V}F_{xy}^2=\sum_{i=0}^k\frac{w_i^2}{\binom d{s_i}},
 \qquad
 \tr(F^2)=\sum_{x,y\in V}F_{xy}^2=2^{d-1}\sum_{i=0}^k\frac{w_i^2}{\binom d{s_i}}.
 \label{eq:trace_F^2} 
\end{equation}

\begin{lemma}\label{lem:bin_upper}
There exist constants $K_k>0$ and $d_0(k)$, depending only
on $k$, such that for every odd $d\geq d_0(k)$ and every
$0\leq i\leq k$,
\begin{equation*}
\frac{1}{\binom{d}{s_i}}
<K_k\frac{\sqrt{d}}{2^d}.
\end{equation*}
\end{lemma}
\begin{proof}
We prove the result by applying Georgii's local de Moivre--Laplace theorem \cite[Theorem~5.20]{2013GeorgiiBook}. Fix $0<p_1<1$, let $p_2=1-p_1$, and set
\begin{equation*}
  B_{n,p_1}(\{j\})=\binom{n}{j}p_1^jp_2^{n-j},\qquad
  x_n(j)=\frac{j-np_1}{\sqrt{np_1 p_2}},\qquad
  \varphi(x)=\frac{1}{\sqrt{2\pi}}e^{-x^2/2}.
\end{equation*}
Here $p_1$ denotes the binomial success probability. For every fixed $c>0$, the theorem gives
\begin{equation}
  \lim_{n\to\infty}
  \max_{\substack{j\in\{0,\ldots,n\}\\ |x_n(j)|\le c}}
  \left|\frac{\sqrt{np_1p_2}\,B_{n,p_1}(\{j\})}{\varphi(x_n(j))}-1\right|=0.
  \label{eq:limit_bound}
\end{equation}
Take $n=d$ and $p_1=p_2=1/2$. Then $B_{d,1/2}(\{j\})=2^{-d}\binom{d}{j}$, $\sqrt{dp_1 p_2}=\sqrt d/2$, and $x_d(j)=2(j-d/2)/\sqrt d$.

By \eqref{eq:rounding}, write $s_i=d/2+(i+1)\sqrt d+e_{i}$ with $|e_{i}|\le1$. Substituting $j=s_i$ gives
\begin{equation*}
  x_d(s_i)=\frac{2((i+1)\sqrt d+e_{i})}{\sqrt d}
          =2(i+1)+\frac{2e_{i}}{\sqrt d}.
\end{equation*}
Hence $|x_d(s_i)|\le 2(k+1)+2/\sqrt d\le 2(k+2)$ for every $0\le i\le k$. Choose $c=2(k+2)$. This holds for every one of the chosen distances. In these variables, \eqref{eq:limit_bound} reads
\begin{equation*}
  \lim_{d\to\infty}\;
   \max_{\substack{0\le j\le d\\ |x_d(j)|\le c}}
   \left|\frac{(\sqrt d/2)\,2^{-d}\binom{d}{j}}{\varphi(x_d(j))}-1\right|=0,
\end{equation*}
where the maximum is over integers $j$. Taking $\varepsilon=1/2$ in the definition of this limit gives a $d_0(k)$ such that for every $d\ge d_0(k)$,
\begin{equation}
  \max_{\substack{j\in\{0,\ldots,d\}\\ |x_d(j)|\le c}}
   \left|\frac{(\sqrt d/2)\,2^{-d}\binom{d}{j}}{\varphi(x_d(j))}-1\right|
   <\frac12.
   \label{eq:mod_half}
\end{equation}

Increasing $d_0(k)$ if necessary, we may assume that
\begin{equation*}
d_0(k)\geq 4(k+1)^2+5.
\end{equation*}

Fix an odd $d\geq d_0(k)$ and $i\in\{0,\ldots,k\}$.
By \Cref{lem:node-spacing}, $s_i$ is an integer satisfying $0<s_i<d$.
Since $|x_d(s_i)|\leq c$, the term with $j=s_i$
occurs in the maximum in~\eqref{eq:mod_half}.
Thus
\begin{equation*}
 \left|\frac{(\sqrt d/2)\,2^{-d}\binom{d}{s_i}}{\varphi(x_d(s_i))}-1\right|
 \le \max_{\substack{0\le j\le d\\|x_d(j)|\le c}}
 \left|\frac{(\sqrt d/2)\,2^{-d}\binom{d}{j}}{\varphi(x_d(j))}-1\right|
 <\frac12.
\end{equation*}
In particular,
\begin{equation*}
  \frac{(\sqrt d/2)\,2^{-d}\binom{d}{s_i}}{\varphi(x_d(s_i))}>1-\frac12=\frac12.
\end{equation*}

Multiplication by the positive quantity $2\varphi(x_d(s_i))/\sqrt d$ gives
\begin{equation*}
  2^{-d}\binom{d}{s_i}>\frac{\varphi(x_d(s_i))}{\sqrt d}
      \ge\frac{\varphi(c)}{\sqrt d}.
\end{equation*}
The last inequality follows from $|x_d(s_i)|\le c$, since $e^{-x^2/2}\ge e^{-c^2/2}$ on this interval. Taking reciprocals yields
\begin{equation*}
  \frac{1}{\binom{d}{s_i}}
    <\frac{1}{\varphi(2(k+2))}\frac{\sqrt d}{2^d}
    \qquad(0\le i\le k)
\end{equation*}
for all sufficiently large odd $d$. Thus we may take
$K_k=1/\varphi(2(k+2))$.
\end{proof}

Let
\begin{equation*}
M_k=[2(k+2)]^k C_k
\qquad\text{and}\qquad
c_k=\varphi(2(k+2))
=\frac{1}{\sqrt{2\pi}}e^{-2(k+2)^2},
\end{equation*}
where $C_k$ is the constant defined in \eqref{eq:exp_1+modZ}.
By \Cref{lem:interpolation-weights}, we have $|w_i|\leq M_k$ for every
$0\leq i\leq k$. Also, from the proof of \Cref{lem:bin_upper},
\begin{equation*}
\frac{1}{\binom{d}{s_i}}
\leq \frac{\sqrt d}{c_k2^d}
\end{equation*}
for every $0\leq i\leq k$ and all sufficiently large odd $d$.
Substituting these bounds into \eqref{eq:trace_F^2}, we obtain

\begin{align}
\operatorname{tr}(F^2)
&=2^{d-1}\sum_{i=0}^k
  \frac{w_i^2}{\binom{d}{s_i}}  \notag \\
&\leq 2^{d-1}\sum_{i=0}^k
  \frac{M_k^2\sqrt d}{c_k2^d}  \notag \\
&=\frac{(k+1)M_k^2}{2c_k}\sqrt d.  \label{eq:trace_F^2_upper} 
\end{align}

Since $M_k$ and $c_k$ depend only on $k$, and $c_k>0$,
we conclude that $\operatorname{tr}(F^2)=O_k(\sqrt d)$.

Now consider the trace in terms of the eigenvalues. We have already proved
that $\lambda_0=1$ and $\lambda_1=\cdots=\lambda_k=0$. The remaining levels are

\begin{equation*}
 k+1\le j\le \nu=\frac{d-1}{2}.
\end{equation*}
Since $\nu=(d-1)/2$, the above range is nonempty whenever
$d\geq 2k+3$, which follows from the lower bound on $d$
in \Cref{lem:node-spacing}. Recall that the character subspace corresponding
to level $j$ has dimension $m_j=\binom{d}{j}$.
Different levels may correspond to the same numerical
eigenvalue.
For $0\le t<\nu$,
\begin{equation*}
 \frac{\binom d{t+1}}{\binom dt}
 =\frac{d-t}{t+1}=\frac{2\nu+1-t}{t+1}>1,
\end{equation*}
since $(2\nu+1-t)-(t+1)=2(\nu-t)>0$. Hence, for $k+1\le j\le \nu$,
\begin{equation}\label{eq:mult_lower} 
 m_j=\binom dj\ge\binom d{k+1}.
\end{equation}
For sufficiently large $d$,
\begin{equation*}
 (d-k)-\frac d2=\frac{d-2k}{2}\ge\frac32>0.
\end{equation*}

Thus $d-k\ge d/2$. It follows that
\begin{equation*}
 \binom d{k+1}=\frac{d(d-1)\cdots(d-k)}{(k+1)!}
 \ge\frac{(d/2)^{k+1}}{(k+1)!}
 =\underbrace{\frac{1}{2^{k+1}(k+1)!}}_{c'_k}\,d^{k+1}.
\end{equation*}

By \eqref{eq:mult_lower},
\begin{equation}\label{eq:remaining_mult_lower} 
 m_j\ge c'_k d^{k+1}=\Omega_k(d^{k+1})\qquad(k+1\le j\le \nu).
\end{equation}
Since the characters form an orthogonal eigenbasis of $F$,
each level $h$ contributes $m_h\lambda_h^2$ to
$\operatorname{tr}(F^2)$, irrespective of whether its
eigenvalue coincides with that of another level. Moreover, each of these contributions is nonnegative.
Consequently,
\begin{equation}\label{eq:tr_and_mult}
 \tr(F^2)=\sum_{h=0}^\nu m_h\lambda_h^2,\qquad m_j\lambda_j^2\le\tr(F^2).
\end{equation}
Write $C'_k=(k+1)M_k^2/(2c_k)$. Using
\eqref{eq:trace_F^2_upper} and \eqref{eq:remaining_mult_lower} gives
\begin{equation*}
 \lambda_j^2\le\frac{\tr(F^2)}{m_j}
 \le\frac{C'_k\sqrt d}{c'_k d^{k+1}}=\frac{C'_k}{c'_k}d^{1/2-(k+1)}.
\end{equation*}
Thus
\begin{equation*}
 |\lambda_j|\le\sqrt{\frac{C'_k}{c'_k}}\,d^{1/4-(k+1)/2}.
\end{equation*}

Since this bound holds for every $k+1\le j\le \nu=(d-1)/2$, we have
\begin{equation}\label{eq:max_eig_O} 
 \max_{k<j\le(d-1)/2}|\lambda_j|=O_k\!\left(d^{1/4-(k+1)/2}\right).
\end{equation}

\begin{lemma}\label{lem:negative-energy-small-o}
As $d$ tends to infinity through odd integers,
$\mathcal{E}_p^-(F)=o\bigl(d^{-(p-1)/2}\bigr)$.
\end{lemma}
\begin{proof}
Recall that $\lambda_0=1$ and $\lambda_1=\cdots=\lambda_k=0$. Thus every
negative eigenvalue occurs at a level $j>k$, and
\begin{equation}\label{eq:neg_F_ener_upper} 
 \mathcal{E}_p^-(F)=\sum_{\substack{k<j\le \nu\\\lambda_j<0}}m_j|\lambda_j|^p
 \le\sum_{j=k+1}^\nu m_j|\lambda_j|^p .
\end{equation}
Put $\Lambda_d=\max_{k<j\le \nu}|\lambda_j|$. For $j=k+1,\ldots,\nu$, we have
$|\lambda_j|\le \Lambda_d$. Since $p-2>0$, we have $|\lambda_j|^{p-2}\le \Lambda_d^{p-2}$.
Therefore
\begin{equation}\label{eq:mod_lam^p_upper}
 |\lambda_j|^p=|\lambda_j|^{p-2}\lambda_j^2\le \Lambda_d^{p-2}\lambda_j^2.
\end{equation}

It follows from \eqref{eq:tr_and_mult}, \eqref{eq:neg_F_ener_upper} and \eqref{eq:mod_lam^p_upper} that
\begin{equation*}
 \mathcal{E}_p^-(F)\le \Lambda_d^{p-2}\sum_{j=k+1}^\nu m_j\lambda_j^2
 \le \Lambda_d^{p-2}\tr(F^2).
\end{equation*}
By \eqref{eq:trace_F^2_upper} and \eqref{eq:max_eig_O},
there exist constants $B_k',B_k''>0$ such that
\begin{equation*}
 \Lambda_d\le B_k' d^{1/4-(k+1)/2},\qquad\tr(F^2)\le B_k'' d^{1/2}.
\end{equation*}
Consequently,
\begin{equation*}
 \mathcal{E}_p^-(F)\le (B_k')^{p-2} B_k''\,d^{(p-2)(1/4-(k+1)/2)+1/2}.
\end{equation*}
The exponent simplifies to

 \begin{align*}
 (p-2)\left(\frac14-\frac{k+1}{2}\right)+\frac12
 &=\frac{p-2}{4}+\frac12-\frac{(k+1)(p-2)}2\\
 &=\frac p4-\frac{(k+1)(p-2)}2.
 \end{align*}

Put $C_{k,p}=(B'_k)^{p-2}B''_k$.
For all sufficiently large odd $d$,
\begin{equation*}
\mathcal E_p^-(F)
\leq C_{k,p}\,d^{p/4-(k+1)(p-2)/2}.
\end{equation*}
Set
\begin{equation*}
\begin{aligned}
\delta
&=-\frac{p-1}{2}-\frac{p}{4}
  +\frac{(k+1)(p-2)}{2}\\
&=\frac{p-2}{2}
\left(k-\frac{p+2}{2(p-2)}\right)>0,
\end{aligned}
\end{equation*}
where the strict inequality follows from the choice of $k$.
Thus, for all sufficiently large odd $d$,
\begin{equation*}
 0\le\frac{\mathcal{E}_p^-(F)}{d^{-(p-1)/2}}
 \le\frac{C_{k,p}d^{-(p-1)/2-\delta}}{d^{-(p-1)/2}}=\frac{C_{k,p}}{d^\delta}.
\end{equation*}
Since $\delta>0$,
\begin{equation*}
 \lim_{\substack{d\to\infty\\d\text{ odd}}}\frac{C_{k,p}}{d^\delta}=0.
\end{equation*}
The squeeze theorem gives
\begin{equation*}
 \lim_{\substack{d\to\infty\\d\text{ odd}}}
 \frac{\mathcal{E}_p^-(F)}{d^{-(p-1)/2}}=0,\qquad\text{that is,}\qquad
 \mathcal{E}_p^-(F)=o\!\left(d^{-(p-1)/2}\right).
\end{equation*}
\end{proof}
\begin{note}
  The strict inequality in the choice of $k$ is essential for the above estimate. If $\delta=0$, the argument would yield only $\mathcal E_p^-(F)=O_{k,p}(d^{-(p-1)/2})$, which would not suffice to establish the conclusion of \Cref{lem:negative-energy-small-o}.
\end{note}
Define the support graph $\operatorname{supp}F$ on $V$ by declaring $x\sim y$
whenever $F_{xy}\ne0$. The vertices $x$ and $y$ are adjacent exactly when
$\operatorname{dist}(x,y)=s_i$ for some $i=0,1,\ldots,k$ with $w_i\ne0$.
In particular, $x\sim y$ implies $\operatorname{dist}(x,y)\ge s_0$.

Set $c=d/(2s_0-d)$. By \Cref{lem:node-spacing}, we have $d/2<s_0<d$, and hence
\begin{equation*}
0<2s_0-d<d.
\end{equation*}
Consequently, $c>1$, so that $1+c>2$.
\begin{lemma}\label{lem:chi_pos_ener_F}
For all sufficiently large odd $d$,
\begin{equation*}
 \chi_v(\operatorname{supp}F)\le1+c,\qquad
 \mathcal{E}_p^+(F)>c^{p-1}\mathcal{E}_p^-(F).
\end{equation*}
\end{lemma}
\begin{proof}
Recall that
\begin{equation*}
 s_0=\frac d2+\sqrt d+e_0,\qquad |e_0|\le1.
\end{equation*}
Therefore $2s_0-d=2\sqrt d+2e_0$. Since $-1\le e_0\le1$,
\begin{equation*}
 2\sqrt d-2\le2s_0-d\le2\sqrt d+2.
\end{equation*}
Since $d\ge4$, we have $2\sqrt d-2\ge\sqrt d$ and
$2\sqrt d+2\le2\sqrt d+\sqrt d=3\sqrt d$. Thus
\begin{equation*}
 \sqrt d\le2s_0-d\le3\sqrt d,\qquad
 \frac{1}{3\sqrt d}\le\frac{1}{2s_0-d}\le\frac{1}{\sqrt d}.
\end{equation*}
Multiplication by $d$ gives
\begin{equation}\label{eq:c_bounds} 
 \frac{\sqrt d}{3}\le\frac d{2s_0-d}=c\le\sqrt d.
\end{equation}

For $x=(x_1,\ldots,x_d)\in V$, assign
\begin{equation*}
 v_x=\frac1{\sqrt d}\bigl((-1)^{x_1},\ldots,(-1)^{x_d}\bigr).
\end{equation*}
Then $\norm{v_x}_2^2=d(1/d)=1$. Suppose that $x\sim y$, so that
$\operatorname{dist}(x,y)=s_i$ for some $0\le i\le k$. Then
\begin{equation*}
 \langle v_x,v_y\rangle=\frac{(d-s_i)(1)+s_i(-1)}{d}=1-\frac{2s_i}{d}.
\end{equation*}
Since $s_i\ge s_0$,
\begin{equation*}
 \langle v_x,v_y\rangle\le1-\frac{2s_0}{d}
 =-\frac{2s_0-d}{d}=-\frac1c.
\end{equation*}
It follows that $\chi_v(\operatorname{supp}F)\le1+c$. Next, $\lambda_0=1$ gives
\begin{equation}\label{eq:pos_F_ener_lower} 
 \mathcal{E}_p^+(F)\ge1.
\end{equation}
By \eqref{eq:c_bounds}, $c^{p-1}\le d^{(p-1)/2}$.
Therefore
\begin{equation*}
 0\le c^{p-1}\mathcal{E}_p^-(F)\le d^{(p-1)/2}\mathcal{E}_p^-(F).
\end{equation*}

The right-hand side tends to zero by \Cref{lem:negative-energy-small-o}.

The squeeze theorem gives $c^{p-1}\mathcal{E}_p^-(F)\to0$.
In particular, for every sufficiently large odd $d$, this quantity is less
than $1$. Thus \eqref{eq:pos_F_ener_lower} gives, for
sufficiently large odd $d$,
\begin{equation*}
 c^{p-1}\mathcal{E}_p^-(F)<1\le \mathcal{E}_p^+(F).\qedhere
\end{equation*}
\end{proof}
Fix one such $d$ for which the preceding inequality
holds, along with $F$ and $c$.

\section{Removing the negative entries}\label{sec:removing-negative-entries}

\begin{definition}
If $X$ has singular values $\sigma_j$ (the nonnegative square roots of the eigenvalues of $X^{\mathsf T}X$), its Schatten $p$-norm for $p\ge1$ is $\norm{X}_p=(\sum_j\sigma_j^p)^{1/p}$. Its operator norm for the Euclidean vector norm is $\norm{X}_{\mathrm{op}}=\sup_{\norm{z}_2=1}\norm{Xz}_2=\max_j\sigma_j$. When $X$ is symmetric, its singular values are the absolute values of its eigenvalues. In particular $\mathcal{E}_p^\pm(X)=\norm{X_\pm}_p^p$. We write $T\succeq0$ when $T$ is positive semidefinite, that is, $T$ is symmetric and $z^{\mathsf T}Tz\ge0$ for all $z$.
\end{definition}
For the fixed noninteger $p>2$, put $r=p-1$ and $h=\lfloor r\rfloor+2$.
Then $r>1$ is nonintegral. Since $\lfloor r\rfloor<r<\lfloor r\rfloor+1$,
we have $h-2<r<h-1$.

Take the cycle $C_{2h}$ and label its vertices $0,1,\ldots,2h-1$, with
labels read modulo $2h$. Let $Q=A(C_{2h})$. Let $R$ be the antipodal
permutation matrix, which sends the standard basis vector $e_a$ to $e_{a+h}$.
Thus it pairs each vertex with the vertex halfway around the cycle.

\begin{lemma}\label{lem:cycle-operator-norm}
$\norm{Q}_{\mathrm{op}}=2$.
\end{lemma}
\begin{proof}
By definition,
\begin{equation*}
 \norm{Q}_{\mathrm{op}}=\sup_{\norm{z}_2=1}\norm{Qz}_2.
\end{equation*}
Since $(Qz)_a=z_{a-1}+z_{a+1}$, the triangle inequality gives
\begin{equation*}
 \norm{Qz}_2\le\norm{(z_{a-1})_a}_2+\norm{(z_{a+1})_a}_2=2\norm{z}_2.
\end{equation*}
Thus $\norm{Q}_{\mathrm{op}}\le2$. For the all-ones vector $\mathbf1$,
$Q\mathbf1=2\mathbf1$, so that $\norm{Q\mathbf1}_2/\norm{\mathbf1}_2=2$.

Hence $\norm{Q}_{\mathrm{op}}=2$.
\end{proof}
Since the spectral radius $\rho(Q)=\max_j|\lambda_j(Q)|$ satisfies $\rho(Q)\le\norm{Q}_{\mathrm{op}}$, every eigenvalue $\mu$ of $Q$
satisfies $|\mu|\le2$ by \Cref{lem:cycle-operator-norm}. The eigenvalues of $B=I+uQ$ are $1+u\mu$.
If $0<u<1/2$, then
\begin{equation}\label{eq:B_pos_def}
 1+u\mu\ge1-2u>1-2\cdot\frac12=0.
\end{equation}

Thus $B$ is positive definite, so $B^r$ is well defined. Set
\begin{equation*}
 S_N=\sum_{\ell=0}^{N}\binom r\ell u^\ell Q^\ell,
 \qquad Q^0=I,
\end{equation*}
where $\binom r0=1$ and
\begin{equation*}
 \binom r\ell=\frac{r(r-1)\cdots(r-(\ell-1))}{\ell!},
 \qquad \ell\ge1.
\end{equation*}

\begin{lemma}\label{lem:binomial-series}
$S_N\to B^r$ in the operator norm whenever $0<u<\tfrac12$.
\end{lemma}
\begin{proof}
Fix an orthonormal basis $x^1,\ldots,x^{2h}$ of $\mathbb R^{2h}$ consisting
of eigenvectors of $Q$, with corresponding eigenvalues
$\mu_1,\ldots,\mu_{2h}$. For $1\le i\le 2h$,

 \begin{align*}
 S_Nx^i
 &=\sum_{\ell=0}^N\binom r\ell u^\ell Q^\ell x^i
 =\left(\sum_{\ell=0}^N\binom r\ell(u\mu_i)^\ell\right)x^i,\\
 B^rx^i&=(1+u\mu_i)^r x^i .
 \end{align*}
Then
\begin{equation*}
 (S_N-B^r)x^i=\left(
 \sum_{\ell=0}^N\binom r\ell(u\mu_i)^\ell
 -(1+u\mu_i)^r\right)x^i .
\end{equation*}

Thus $S_N-B^r=U^{\mathsf T}DU$, where $U$ is orthogonal and
\begin{equation*}
 D=\operatorname{diag}\!\left(
 \sum_{\ell=0}^N\binom r\ell (u\mu_i)^\ell-(1+u\mu_i)^r
 \right)_{i=1}^{2h}.
\end{equation*}
Since $\norm{U^{\mathsf T}DU}_{\mathrm{op}}=\norm{D}_{\mathrm{op}}$ for
orthogonal $U$, we have $\norm{S_N-B^r}_{\mathrm{op}}=\norm{D}_{\mathrm{op}}$.
For a diagonal matrix $D$ with diagonal entries $d_j$,
$\norm{D}_{\mathrm{op}}=\max_j|d_j|$. Therefore
\begin{equation*}
 \norm{S_N-B^r}_{\mathrm{op}}
 =\max_i\left|\sum_{\ell=0}^N\binom r\ell(u\mu_i)^\ell
 -(1+u\mu_i)^r\right|.
\end{equation*}
By the generalized binomial theorem, for every real $r$
and $|z|<1$, we have
\begin{equation*}
(1+z)^r=\sum_{\ell=0}^{\infty}\binom r\ell z^\ell.
\end{equation*}
The series converges absolutely for $|z|<1$.
Since $|\mu_i|\leq 2$ and $0<u<1/2$, we have
$|u\mu_i|\leq 2u<1$ for every $i$. Consequently,
\begin{equation*}
(1+u\mu_i)^r
=\sum_{\ell=0}^{\infty}\binom r\ell(u\mu_i)^\ell.
\end{equation*}
It follows that
 \begin{align*}
 \left|\sum_{\ell=0}^N\binom r\ell(u\mu_i)^\ell
        -(1+u\mu_i)^r\right|
 &=\left|\sum_{\ell=N+1}^{\infty}\binom r\ell(u\mu_i)^\ell\right|\\
 &\le\sum_{\ell=N+1}^{\infty}\left|\binom r\ell\right||u\mu_i|^\ell
 \le\sum_{\ell=N+1}^{\infty}\left|\binom r\ell\right|(2u)^\ell .
 \end{align*}
The right-hand side is independent of $\mu_i$ and tends to zero
because the scalar power series converges absolutely at $2u<1$.

Consequently
\begin{equation*}
 \max_i\left|\sum_{\ell=0}^N\binom r\ell(u\mu_i)^\ell
        -(1+u\mu_i)^r\right|\longrightarrow 0 .
\end{equation*}
Thus $\norm{S_N-B^r}_{\mathrm{op}}\to0$, that is, $S_N\to B^r$ in the
operator norm whenever $0<u<\tfrac12$.
\end{proof}

For any $X\in\mathbb R^{2h\times 2h}$, Cauchy--Schwarz gives
 \begin{align*}
 |\tr(X)|
 &\le\sum_{a=0}^{2h-1}|e_a^{\mathsf T}Xe_a|
 \le\sum_{a=0}^{2h-1}\norm{e_a}_2\norm{Xe_a}_2\\
 &=\sum_{a=0}^{2h-1}\norm{Xe_a}_2
 \le\sum_{a=0}^{2h-1}\norm{X}_{\mathrm{op}}\norm{e_a}_2
 =2h\norm{X}_{\mathrm{op}}.
 \end{align*}
Hence the trace is continuous in the operator norm. Set $X=(S_N-B^r)R$.
Then
 \begin{align*}
 |\tr(X)|&=|\tr(S_NR)-\tr(B^rR)|\\
 &\le 2h\norm{S_N-B^r}_{\mathrm{op}}\norm{R}_{\mathrm{op}}
 =2h\norm{S_N-B^r}_{\mathrm{op}}.
 \end{align*}
Using \Cref{lem:binomial-series} we obtain $|\tr(S_NR)-\tr(B^rR)|\to0$.

That is, $\lim_{N\to\infty}\tr(S_NR)=\tr(B^rR)$. Thus, by linearity
of the trace,
 \begin{align}
 g(u):=\tr(B^rR)
 &=\lim_{N\to\infty}\tr(S_NR)   \notag \\
 &=\lim_{N\to\infty}\tr\!\left(\sum_{\ell=0}^N\binom r\ell u^\ell Q^\ell R\right)  \notag \\
 &=\lim_{N\to\infty}\sum_{\ell=0}^N\binom r\ell u^\ell\tr(Q^\ell R)  \notag \\
 &=\sum_{\ell=0}^{\infty}\binom r\ell u^\ell\tr(Q^\ell R),
 \qquad 0<u<\tfrac12 .    \label{eq:g_def}
 \end{align}

By \eqref{eq:g_def}, we may write
\begin{equation*}
g(u)=\sum_{\ell=0}^{\infty}a_\ell u^\ell,
\qquad
a_\ell=\binom r\ell\operatorname{tr}(Q^\ell R).
\end{equation*}
We now determine the first nonzero coefficient of this
power series. For every integer $\ell\geq 0$, we have
 \begin{align*}
 \tr(Q^\ell R)
 &=\sum_{a=0}^{2h-1}e_a^{\mathsf T}Q^\ell R e_a
 =\sum_{a=0}^{2h-1}e_a^{\mathsf T}Q^\ell e_{a+h}   \\
 &=\sum_{a=0}^{2h-1}(Q^\ell)_{a,a+h}. 
 \end{align*}
If $\ell<h$, there are no walks of length $\ell$ from $a$ to $a+h$ in
$C_{2h}$.

Thus $\tr(Q^\ell R)=0$ for $\ell<h$. If $\ell=h$, there are exactly two
such walks from $a$. One takes $h$ steps clockwise and the other takes
$h$ steps anticlockwise. Thus
\begin{equation*}
 \tr(Q^hR)=2h\cdot 2=4h.
\end{equation*}
The coefficient of $u^h$ is therefore $4h\binom rh$, and every earlier
coefficient is zero.

\begin{lemma}\label{lem:negative-trace_BR}
For sufficiently small $u>0$, $\tr(B^rR)<0$.
\end{lemma}
\begin{proof}
First note that $\binom rh<0$. To see this, put $q=\lfloor r\rfloor$.
Then $q<r<q+1$ and $h=q+2$. Therefore
\begin{equation*}
 \binom rh=
 \frac{\overbrace{r(r-1)\cdots(r-q)}^{>0}\,
       \overbrace{(r-(q+1))}^{<0}}{(q+2)!}<0 .
\end{equation*}
By the preceding argument, if $g(u)=\sum_{\ell=0}^{\infty}a_\ell u^\ell$,
then $a_0=\cdots=a_{h-1}=0$ and $a_h=4h\binom rh<0$. For
$0<u<\tfrac12$,
\begin{equation*}
 \frac{g(u)}{u^h}=a_h+a_{h+1}u+a_{h+2}u^2+\cdots .
\end{equation*}

By \eqref{eq:g_def}, the scalar power series
$\sum_{\ell=0}^{\infty}a_\ell u^\ell$ converges for
every $0<u<1/2$. In particular, it converges at
$u_0=1/3$.

We now use the fact that if a power series
$\sum_{\ell=0}^{\infty}a_\ell u^\ell$ converges at
some $u_0\neq 0$, then it converges absolutely at
every $u$ satisfying $|u|<|u_0|$. Hence the series
converges absolutely at $\eta=1/4$.
Let
\begin{equation*}
S'_N=\sum_{\ell=0}^N|a_\ell|\eta^\ell
\qquad\text{and}\qquad
S=\lim_{N\to\infty}S'_N<\infty.
\end{equation*}
For every integer $N\geq h+1$, set

\begin{align*}
 M_N
 &=\sum_{\ell=h+1}^{N}|a_\ell|\eta^{\ell-h-1}
 =\eta^{-(h+1)}\sum_{\ell=h+1}^{N}|a_\ell|\eta^\ell   \\
 &=\eta^{-(h+1)}(S'_N-S'_h).  
\end{align*}
Since $h$ and $\eta$ are fixed, $S'_h$ is a fixed finite sum and
$\eta^{-(h+1)}=4^{h+1}$ is a fixed finite constant. Thus
\begin{equation*}
 \lim_{N\to\infty}M_N=\eta^{-(h+1)}(S-S'_h)<\infty.
\end{equation*}
Set
\begin{equation*}
 M:=\lim_{N\to\infty}M_N
 =\sum_{\ell=h+1}^{\infty}|a_\ell|\eta^{\ell-h-1}<\infty .
\end{equation*}

For $0<u\le\eta$ we obtain
 \begin{align*}
 \left|\frac{g(u)}{u^h}-a_h\right|
 &=\left|u\sum_{\ell=h+1}^{\infty}a_\ell u^{\ell-h-1}\right|\\
 &\le u\sum_{\ell=h+1}^{\infty}|a_\ell|u^{\ell-h-1}\le uM.
 \end{align*}
Here $M$ is fixed, so $\lim \limits_{u\rightarrow0^+}uM=0$. By the squeeze
theorem,
\begin{equation*}
 \lim \limits_{u\rightarrow0^+}\frac{g(u)}{u^h}=a_h=4h\binom rh .
\end{equation*}
Now set $\varepsilon=-a_h/2>0$. By the definition of convergence,
there is a $\delta_1>0$ such that, whenever $0<u<\delta_1$,

\begin{equation*}
 \left|\frac{g(u)}{u^h}-a_h\right|< -\frac{a_h}{2}
 \quad\Longrightarrow\quad
 \frac{g(u)}{u^h}<a_h-\frac{a_h}{2}=\frac{a_h}{2}<0.
\end{equation*}

Multiplication by $u^h>0$ gives $g(u)<(a_h/2)u^h<0$. Thus
$\tr(B^rR)<0$ for $0<u<\delta_1$.
\end{proof}

From here onwards, fix a $u$ with $0<u<\tfrac12$ for which
\cref{lem:negative-trace_BR} holds. Thus $B$ is fixed, and $t$
varies in the following argument. For $|t|<1-2u$ define
\begin{equation*}
 f(t)=\tr\bigl((B+tR)^p\bigr).
\end{equation*}
Since
\begin{equation*}
 QRe_a=Qe_{a+h}=e_{a+h-1}+e_{a+h+1}=RQe_a
\end{equation*}
and the $e_a$ form a basis of $\mathbb R^{2h}$, we have $QR=RQ$.
Consequently, $B=I+uQ$ commutes with $R$. Since $B$ and $R$ commute, every eigenspace of $B$ is
invariant under $R$. Indeed, if $Bv=bv$, then
\begin{equation*}
B(Rv)=R(Bv)=bRv.
\end{equation*}
Since $R$ is real symmetric, its restriction to each
eigenspace of $B$ admits an orthonormal eigenbasis.
Taking the union of these bases gives a common orthonormal
eigenbasis $v_1,\ldots,v_{2h}$ of $B$ and $R$.

Write
\begin{equation*}
Bv_j=b_jv_j
\qquad\text{and}\qquad
Rv_j=\tau_jv_j.
\end{equation*}
By \eqref{eq:B_pos_def}, $b_j\geq 1-2u>0$. Moreover, since $R^2=I$,
we have $\tau_j\in\{-1,1\}$. In this fixed basis,
\begin{equation*}
(B+tR)v_j=(b_j+t\tau_j)v_j.
\end{equation*}
If $|t|<1-2u$, then
\begin{equation*}
b_j+t\tau_j
\geq b_j-|t|
\geq 1-2u-|t|>0
\end{equation*}
for every $j$. Hence
\begin{equation}\label{eq:B+tR_pos_def}
 B+tR\ \text{is positive definite whenever}\ |t|<1-2u .
\end{equation}
Therefore, when $|t|<1-2u$,

 \begin{align*}
 f'(t)&=\frac{\mathrm d}{\mathrm dt}\tr\bigl((B+tR)^p\bigr)
       =\frac{\mathrm d}{\mathrm dt}\sum_{j=1}^{2h}
                       (b_j+t\tau_j)^p\\
 &=\sum_{j=1}^{2h}\frac{\mathrm d}{\mathrm dt}(b_j+t\tau_j)^p
 =\sum_{j=1}^{2h}p(b_j+t\tau_j)^{p-1}\tau_j.
 \end{align*}
In particular,
\begin{equation}\label{eq:f_prime_at_zero} 
 f'(0)=p\sum_{j=1}^{2h}b_j^{p-1}\tau_j .
\end{equation}

Note that
\begin{equation*}
 B^{p-1}Rv_j=B^{p-1}\tau_jv_j=b_j^{p-1}\tau_jv_j .
\end{equation*}

Thus $\tr(B^{p-1}R)=\sum_{j=1}^{2h}b_j^{p-1}\tau_j$.
Since $r=p-1$, \eqref{eq:f_prime_at_zero} and
\cref{lem:negative-trace_BR} give
\begin{equation*}
 f'(0)=p\tr(B^rR)<0.
\end{equation*}

\begin{lemma}\label{lem:positive-perturbation}
There is a sufficiently small $t>0$ such that $C=B+tR$ is positive
definite, $\rho=\norm{C}_p/\norm{B}_p<1$, and $0\le B\le C$
entrywise.
\end{lemma}
\begin{proof}
Let $\kappa=f'(0)<0$. By the definition of the derivative,
\begin{equation*}
 \lim_{t\to0}\frac{f(t)-f(0)}{t}=\kappa .
\end{equation*}
For $\varepsilon=-\kappa/2>0$, there exists $0<\delta_2\leq 1-2u$ such that, whenever $0<|t|<\delta_2$,
\begin{equation*}
 \left|\frac{f(t)-f(0)}t-\kappa\right|<-\frac \kappa2
 \quad\Longrightarrow\quad
 \frac{f(t)-f(0)}t<\kappa-\frac \kappa2=\frac \kappa2<0.
\end{equation*}
For $0<t<\delta_2$, multiplication by $t>0$ gives $f(t)-f(0)<0$. Fix one such $t$ and put $C=B+tR$. Since $t<\delta_2\leq 1-2u$, \eqref{eq:B+tR_pos_def} shows
that $C$ is positive definite.

For a positive definite matrix, its singular values
coincide with its eigenvalues. Hence
\begin{equation*}
 \norm{C}_p^p=\tr(C^p)=\tr\bigl((B+tR)^p\bigr)
 =f(t)< f(0)=\norm{B}_p^p .
\end{equation*}
Since $B$ and $C$ are positive definite, both $\norm{B}_p$ and $\norm{C}_p$ are strictly positive. It follows that
\begin{equation*}
0<\rho:=\frac{\norm{C}_p}{\norm{B}_p}<1.
\end{equation*} 
Clearly $0\le B$ entrywise.
For all $a,b$,
\begin{equation*}
 C_{ab}-B_{ab}=tR_{ab}
 =\begin{cases}
 t,& b\equiv a+h\pmod{2h},\\
 0,&\text{otherwise}.
 \end{cases}
\end{equation*}
Thus $C_{ab}\ge B_{ab}$ and $0\le B\le C$ entrywise.
\end{proof}

Henceforth, fix $t$ that satisfies the conclusion of \Cref{lem:positive-perturbation}, together with the matrices
$B$ and $C$ and the constant
$\rho=\norm{C}_p/\norm{B}_p\in(0,1)$.

Let $N$ be the entrywise negative part of $F$, defined by
\begin{equation*}
N_{xy}=\max\{-F_{xy},0\}.
\end{equation*}
Here $N$ is defined entrywise, whereas $F_-$ denotes the
negative spectral part of $F$. In particular,
\begin{equation*}
(F+N)_{xy}=\max\{F_{xy},0\}.
\end{equation*}
Thus both $N$ and $F+N$ are entrywise nonnegative.
Moreover, since $F$ is symmetric and has zero diagonal,
the same properties hold for $N$.

\begin{definition}[Tensor product]
If $U'=(U'_{ij})$ and $V'=(V'_{\alpha\beta})$ are matrices, their tensor product $U' \otimes V'$ is the block matrix whose $(i,j)$-block is $U'_{ij}V'$. Thus $(U' \otimes V')_{(i,\alpha),(j,\beta)}=U' _{ij}V'_{\alpha\beta}$. We write $(U')^{\otimes m}$ for the tensor product of $m$ copies of $U'$.
\end{definition}

With $d,F,N,B$ and $C$ fixed, define, for each positive
integer $m$,
\begin{equation}\label{eq:W_m_def}
 W_m=F\otimes B^{\otimes m}+N\otimes C^{\otimes m}.
\end{equation}

A row of either tensor power, $B^{\otimes m}$ or $C^{\otimes m}$,
is indexed by a tuple $\alpha=(\alpha_1,\ldots,\alpha_m)$ of cycle
vertices, and a column by a tuple $\beta=(\beta_1,\ldots,\beta_m)$.
The entry formulas are
\begin{equation*}
 (B^{\otimes m})_{\alpha\beta}=\prod_{j=1}^m B_{\alpha_j\beta_j},
 \qquad
 (C^{\otimes m})_{\alpha\beta}=\prod_{j=1}^m C_{\alpha_j\beta_j}.
\end{equation*}

Recall that $0\le B_{\alpha_j\beta_j}\le C_{\alpha_j\beta_j}$ for every $j$. Multiplying these nonnegative factors preserves the inequality. Thus $B^{\otimes m}\le C^{\otimes m}$ entrywise, so $C^{\otimes m}-B^{\otimes m}$ is entrywise nonnegative.

\begin{lemma}\label{lem:weight-nonnegative}
For each positive integer $m$, the matrix $W_m$ is entrywise nonnegative.
\end{lemma}
\begin{proof}
The matrices $F+N$, $N$, $B^{\otimes m}$ and $C^{\otimes m}-B^{\otimes m}$ are all entrywise nonnegative. Therefore
\begin{align*}
W_m
 &= F\otimes B^{\otimes m}+N\otimes B^{\otimes m}
    +N\otimes C^{\otimes m}-N\otimes B^{\otimes m}\\
 &= (F+N)\otimes B^{\otimes m}
    +N\otimes(C^{\otimes m}-B^{\otimes m})\ge 0
\end{align*}

entrywise.
\end{proof}

The rows and columns of $W_m$ are indexed by pairs $(x,\alpha)$, where $x\in V$ and $\alpha$ is an $m$-tuple of cycle vertices. The block formula gives
\begin{equation*}
 (W_m)_{(x,\alpha),(y,\beta)}
 =F_{xy}(B^{\otimes m})_{\alpha\beta}
  +N_{xy}(C^{\otimes m})_{\alpha\beta}.
\end{equation*}
When $F_{xy}=0$, we have $N_{xy}=0$, so
\begin{equation}\label{eq:F_zero} 
 F_{xy}=0\quad\Longrightarrow\quad
 (W_m)_{(x,\alpha),(y,\beta)}=0
 \quad\text{for all }\alpha,\beta.
\end{equation}
Since $F_{xx}=0$ for every $x\in V$, \eqref{eq:F_zero}
gives
\begin{equation*}
(W_m)_{(x,\alpha),(x,\beta)}=0
\end{equation*}
for every $x\in V$ and all $m$-tuples $\alpha,\beta$.
In particular, $W_m$ has zero diagonal.

Moreover, $F$, $N$, $B$ and $C$ are real symmetric
matrices. Since
$(U'\otimes V')^T=(U')^T\otimes (V')^T$, it follows from
\eqref{eq:W_m_def} that $W_m$ is real symmetric. Together with
\Cref{lem:weight-nonnegative}, this shows that $W_m$ is a real symmetric,
entrywise nonnegative matrix with zero diagonal.

Define the support graph $\operatorname{supp}W_m$ on
the vertex set
\begin{equation*}
V\times\{0,1,\ldots,2h-1\}^{m}
\end{equation*}
by declaring two distinct vertices $(x,\alpha)$ and
$(y,\beta)$ to be adjacent if and only if
\begin{equation*}
(W_m)_{(x,\alpha),(y,\beta)}\neq 0.
\end{equation*}
Thus $\operatorname{supp}W_m$ is a finite simple graph
of order $2^{d-1}(2h)^m$.
\begin{lemma}\label{lem:chi-W_m}
If $\{(x,\alpha),(y,\beta)\}\in E(\operatorname{supp}W_m)$, then $\{x,y\}\in E(\operatorname{supp}F)$. Moreover,
$\chi_v(\operatorname{supp}W_m)\le 1+c$.
\end{lemma}
\begin{proof}
If $\{(x,\alpha),(y,\beta)\}\in E(\operatorname{supp}W_m)$, then $(W_m)_{(x,\alpha),(y,\beta)}\ne 0$. By \cref{eq:F_zero}, $F_{xy}\ne0$, so $\{x,y\}\in E(\operatorname{supp}F)$.

Recall that the assignment $(v_x)_{x\in V}$ gives a vector $(1+c)$-coloring of $\operatorname{supp}F$. To each vertex $(x,\alpha)$ of $\operatorname{supp}W_m$ assign the vector $w_{(x,\alpha)}:=v_x$. Then $\norm{w_{(x,\alpha)}}_2=1$ for every $(x,\alpha)$. If $(x,\alpha)\sim(y,\beta)$, then
\begin{equation*}
 \langle w_{(x,\alpha)},w_{(y,\beta)}\rangle
 =\langle v_x,v_y\rangle\le -\frac1c.
\end{equation*}
Hence the assignment $(w_{(x,\alpha)})_{(x,\alpha)}$ gives a vector $(1+c)$-coloring of $\operatorname{supp}W_m$. Thus $\chi_v(\operatorname{supp}W_m)\le 1+c$.
\end{proof}

Choose $a=c^{1-1/p}$ and, for each real symmetric matrix $X$, set
\begin{equation}\label{eq:D_def}
 D(X):=\norm{X_+}_p-a\norm{X_-}_p .
\end{equation}
The choice of $a$ ensures that $a^p=c^{p-1}$.
Since $\mathcal E_p^\pm(X)=\|X_\pm\|_p^p$, we have
\begin{equation*}
\begin{aligned}
D(X)>0
&\Longleftrightarrow
\norm{X_+}_p>a\norm{X_-}_p\\
&\Longleftrightarrow
\norm{X_+}_p^p>a^p\norm{X_-}_p^p\\
&\Longleftrightarrow
\mathcal E_p^+(X)>c^{p-1}\mathcal E_p^-(X).
\end{aligned}
\end{equation*}
In particular, by \Cref{lem:chi_pos_ener_F} and our choice of $d$ at
the end of Section~2, we have
\begin{equation*}
D(F)>0.
\end{equation*}
\begin{lemma}\label{lem:D_Lipsch}
For real symmetric matrices $X$ and $Y$ of the same order,
\begin{equation*}
 |D(X)-D(Y)|\le (1+a)\norm{X-Y}_p .
\end{equation*}
\end{lemma}
\begin{proof}
We first prove the variational formula for $\norm{X_+}_p$:
\begin{equation}\label{eq:positive-part-variational}
 \norm{X_+}_p=\max_{\substack{T\succeq0\\\norm{T}_q\le1}}\tr(XT),
 \qquad q=\frac{p}{p-1}.
\end{equation}
Take $T\succeq0$ with $\norm{T}_q\le1$. Then
\begin{align*}
 \tr(XT)&=\tr(X_+T)-\tr(X_-T)\le\tr(X_+T)   \\
 &\le\norm{X_+}_p\norm{T}_q\le\norm{X_+}_p .  
\end{align*}

The first inequality follows from the fact that $X_-\succeq 0$ and $T\succeq 0$. The second inequality follows from H\"older's inequality for Schatten norms. For equality, if $X_+\ne0$, choose $T=X_+^{p-1}/\norm{X_+}_p^{p-1}$. If $X_+=0$, choose $T=0$. This proves the formula.

For every admissible $T$ in \cref{eq:positive-part-variational},
\begin{align*}
 \tr(XT)&=\tr(YT)+\tr((X-Y)T)   \\
 &\le\norm{Y_+}_p+\norm{(X-Y)_+}_p \\
 &\le\norm{Y_+}_p+\norm{X-Y}_p . 
\end{align*}
The first inequality above follows by applying \eqref{eq:positive-part-variational}
to the real symmetric matrices $Y$ and $X-Y$ separately,
with the same admissible matrix $T$. For the second
inequality, observe that for every real symmetric matrix $U$,
\begin{equation*}
\norm{U}_p^p=\norm{U_+}_p^p+\norm{U_-}_p^p.
\end{equation*}
In particular, $\|U_+\|_p\leq\|U\|_p$.
Applying this to $U=X-Y$ gives the desired inequality. Taking the maximum over $T$ gives $\norm{X_+}_p\le\norm{Y_+}_p+\norm{X-Y}_p$.

Hence $\norm{X_+}_p-\norm{Y_+}_p\le\norm{X-Y}_p$. Interchanging $X$ and $Y$ gives $\norm{Y_+}_p-\norm{X_+}_p\le\norm{X-Y}_p$. Thus
\begin{equation}\label{eq:positive-part-lipschitz} 
 \bigl|\norm{X_+}_p-\norm{Y_+}_p\bigr|\le\norm{X-Y}_p.
\end{equation}
Applying \cref{eq:positive-part-lipschitz} to $-X$ and $-Y$, and using $X_-=(-X)_+$, gives
\begin{equation}\label{eq:negative-part-lipschitz} 
 \bigl|\norm{X_-}_p-\norm{Y_-}_p\bigr|\le\norm{X-Y}_p.
\end{equation}
Now
\begin{align*}
 D(X)-D(Y)
 &=\norm{X_+}_p-a\norm{X_-}_p-\norm{Y_+}_p+a\norm{Y_-}_p  \\
 &=\bigl(\norm{X_+}_p-\norm{Y_+}_p\bigr)
   -a\bigl(\norm{X_-}_p-\norm{Y_-}_p\bigr).  
\end{align*}
Therefore \cref{eq:positive-part-lipschitz,eq:negative-part-lipschitz} yield

\begin{align*}
 |D(X)-D(Y)|
 &\le\bigl|\norm{X_+}_p-\norm{Y_+}_p\bigr|
    +a\bigl|\norm{X_-}_p-\norm{Y_-}_p\bigr| \\
 &\le\norm{X-Y}_p+a\norm{X-Y}_p
  =(1+a)\norm{X-Y}_p.  
\end{align*}\qedhere

\end{proof}
Recall that $B$ is positive definite. Hence all the
eigenvalues of $B^{\otimes m}$ are positive, being
products of eigenvalues of $B$.

Let $\{u_i\}$ and $\{v_j\}$ be orthonormal eigenbases
of $F$ and $B^{\otimes m}$, respectively, with
corresponding eigenvalues $\lambda_i$ and $\mu_j$.
Then $\{u_i\otimes v_j\}_{i,j}$ is an orthonormal basis
of the tensor product space, and
\begin{equation*}
\begin{aligned}
(F\otimes B^{\otimes m})(u_i\otimes v_j)
&=(Fu_i)\otimes(B^{\otimes m}v_j)\\
&=\lambda_i\mu_j(u_i\otimes v_j).
\end{aligned}
\end{equation*}
Since $\mu_j>0$, we have
\begin{equation*}
\max\{\lambda_i\mu_j,0\}
=\mu_j\max\{\lambda_i,0\}
\end{equation*}
and
\begin{equation*}
\max\{-\lambda_i\mu_j,0\}
=\mu_j\max\{-\lambda_i,0\}.
\end{equation*}
Thus the corresponding matrices act identically on
every vector of the above orthonormal eigenbasis.
Consequently,
 \begin{align}
 (F\otimes B^{\otimes m})_+&=F_+\otimes B^{\otimes m}, \notag \\
 (F\otimes B^{\otimes m})_-&=F_-\otimes B^{\otimes m}.  \label{eq:tensor-parts}
 \end{align}

For symmetric matrices $U_1$ and $U_2$ with eigenvalues $\lambda_i$ and $\mu_j$, respectively,
\begin{align}
 \norm{U_1 \otimes U_2}_p^p
 &=\sum_{i,j}|\lambda_i\mu_j|^p
  =\left(\sum_i|\lambda_i|^p\right)\left(\sum_j|\mu_j|^p\right)   \notag \\
 &=\norm{U_1}_p^p\norm{U_2}_p^p.   \label{eq:tensor-schatten}
\end{align}
Therefore
\begin{align}
 D(F\otimes B^{\otimes m})
 &=\norm{(F\otimes B^{\otimes m})_+}_p
   -a\norm{(F\otimes B^{\otimes m})_-}_p   \notag \\
 &=\norm{F_+\otimes B^{\otimes m}}_p-a\norm{F_-\otimes B^{\otimes m}}_p
       &&\text{(by \cref{eq:tensor-parts})}  \notag \\
 &=\norm{F_+}_p\norm{B}_p^m-a\norm{F_-}_p\norm{B}_p^m
       &&\text{(by \cref{eq:tensor-schatten})}  \notag \\
 &=\norm{B}_p^mD(F).  \label{eq:tensor-defect} 
\end{align}

\begin{lemma}\label{lem:D_W_m_pos}
For all sufficiently large $m$, we have $D(W_m)>0$.
\end{lemma}
\begin{proof}
By \Cref{lem:D_Lipsch}, for any two real symmetric matrices $X$
and $Y$ of the same order, we have
\begin{equation*}
D(X)\geq D(Y)-(1+a)\norm{X-Y}_p.
\end{equation*}
Taking $X=W_m$ and $Y=F\otimes B^{\otimes m}$,
we obtain from \eqref{eq:W_m_def} that
\begin{equation*}
X-Y=N\otimes C^{\otimes m}.
\end{equation*}
Consequently,
\begin{align*}
 D(W_m)
 &\ge D(F\otimes B^{\otimes m})-(1+a)\norm{N\otimes C^{\otimes m}}_p
     &&\text{(by the definition of $W_m$)}  \\
 &=\norm{B}_p^mD(F)-(1+a)\norm{N}_p\norm{C}_p^m
     &&\text{(by \cref{eq:tensor-schatten,eq:tensor-defect})}.   
\end{align*}
Since $\norm{B}_p>0$ and $\rho=\norm{C}_p/\norm{B}_p$, it follows that
\begin{equation}\label{eq:D_B_lower}
 \frac{D(W_m)}{\norm{B}_p^m}\ge D(F)-(1+a)\norm{N}_p\rho^m .
\end{equation}
Here $F$, $N$, $a$, $B$ and $C$ are fixed. Since
$0<\rho<1$, we have $\rho^m\to 0$, and consequently
$(1+a)\|N\|_p\rho^m\to 0$. Recall that $D(F)>0$.
Taking $\varepsilon=D(F)/2$, we obtain a positive integer
$m_0$ that may depend on $d$. Then, for every $m\geq m_0$,
\begin{equation*}
 (1+a)\norm{N}_p\rho^m<\frac{D(F)}2.
\end{equation*}

Thus, for every $m\ge m_0$, \cref{eq:D_B_lower} gives
\begin{equation*}
 \frac{D(W_m)}{\norm{B}_p^m}
 \ge D(F)-(1+a)\norm{N}_p\rho^m
 >D(F)-\frac{D(F)}2>0.\qedhere
\end{equation*}
\end{proof}

\section{Passing to a simple graph}\label{sec:unweighted-realization}
Fix a matrix $W'=W_m$ of order $b$ satisfying $D(W_m)>0$, as in \cref{lem:D_W_m_pos}. To obtain edge probabilities, we rescale $W'$ so that its largest entry is one. Let $M=\max_{i,j}W'_{ij}$. Since $D(W')>0$, the nonnegative matrix $W'$ is nonzero and $M>0$.

The matrix $W'/M$ is nonzero and symmetric, has nonnegative entries and has zero diagonal, since $W'$ has these properties. Since $M>0$, dividing $W'$ by $M$ preserves the signs
of its eigenvalues and leaves its eigenvectors unchanged.
Consequently,
\begin{equation*}
\left(\frac{W'}{M}\right)_+
=\frac{W'_+}{M},
\qquad
\left(\frac{W'}{M}\right)_-
=\frac{W'_-}{M}.
\end{equation*}
By the definition of $D$ in \eqref{eq:D_def} and the homogeneity
of the Schatten norm, we obtain
\begin{equation*}
 D\!\left(\frac{W'}M\right)=\frac{D(W')}M>0.
\end{equation*}
From now on, let $W=W'/M$. By the choice of $M$,
we have $0\leq W_{ij}\leq 1$ for every $i,j$. Moreover, since $M>0$,
\begin{equation*}
W_{ij}=0\quad\Longleftrightarrow\quad W'_{ij}=0.
\end{equation*}
Thus
\begin{equation*}
\operatorname{supp}W
=\operatorname{supp}W'
=\operatorname{supp}W_m.
\end{equation*}
Label the vertices of this common support graph by
$1,\ldots,b$. For an integer $L\ge1$, set $P=W\otimes J_L$, where $J_L$ is the all-ones matrix of order $L$. Label the copies of vertex $i$ by $(i,1),\ldots,(i,L)$. Then
\begin{equation*}
 P_{(i,r),(j,s)}=W_{ij}(J_L)_{rs}=W_{ij}.
\end{equation*}
We use $P_{(i,r),(j,s)}$ as the probability of an edge
between distinct vertices $(i,r)$ and $(j,s)$.
For this fixed $L$, let
\begin{equation*}
\mathcal V_L=[b]\times[L]
\end{equation*}
and let $\Omega$ be the finite set of all simple graphs
on the labelled vertex set $\mathcal V_L$.
We equip $\Omega$ with the probability distribution
specified below.

Let $A$ denote the adjacency matrix of the random graph.
Set $A_{xx}=0$ for every $x\in\mathcal V_L$.
For each unordered pair of distinct vertices
$x=(i,r)$ and $y=(j,s)$, independently of all other
unordered pairs, set
\begin{equation*}
 A_{xy}=A_{yx}=
 \begin{cases}
  1 &\text{with probability }W_{ij},\\
  0 &\text{with probability }1-W_{ij}.
 \end{cases}
\end{equation*}

More explicitly, for $e=\{x,y\}\in\binom{\mathcal V_L}{2}$,
write $P_e=P_{xy}$. By independence, the probability
of a graph $H\in\Omega$ is
\begin{equation*}
\Pr(\{H\})
=
\prod_{e\in E(H)}P_e
\prod_{e\in\binom{\mathcal V_L}{2}\setminus E(H)}
(1-P_e).
\end{equation*}
In particular, an edge with probability zero is absent
from every graph of positive probability, whereas an
edge with probability one is present in every such graph.

For each pair,
\begin{equation*}
 \mathbb{E}[A_{xy}]=1\cdot W_{ij}+0\cdot(1-W_{ij})=W_{ij}=P_{xy}.
\end{equation*}
Moreover, for $x=(i,r)$, we have
\begin{equation*}
\mathbb E[A_{xx}]=0=W_{ii}=P_{xx},
\end{equation*}
since $W$ has zero diagonal. Thus $\mathbb E[A]=P$.

\begin{lemma}\label{lem:prob_chi}
Every graph having positive probability in the above construction has vector chromatic number at most $1+c$.
\end{lemma}
\begin{proof}
Let $H\in\Omega$ satisfy $\Pr(\{H\})>0$.
Since $\operatorname{supp}W=\operatorname{supp}W_m$,
\Cref{lem:chi-W_m} gives a vector $(1+c)$-coloring of
$\operatorname{supp}W$. Let $u_i$ denote the unit vector
assigned to vertex $i$ in this coloring.

Assign the vector $u_i$ to every copy $(i,r)$ of vertex $i$.
Suppose that $x=(i,r)$ and $y=(j,s)$ are adjacent in $H$.
Since $\Pr(\{H\})>0$, we have
\begin{equation*}
0<\Pr(\{H\})
\leq\Pr(A_{xy}=1)
=P_{xy}=W_{ij}.
\end{equation*}

Since $W_{ij}>0$ and $W_{ii}=0$, we have $i\ne j$ and
$\{i,j\}\in E(\operatorname{supp}W)$. Consequently,
\begin{equation*}
\langle u_i,u_j\rangle\leq -\frac{1}{c}.
\end{equation*}
Thus the assignment is a vector $(1+c)$-coloring of $H$,
and hence $\chi_v(H)\leq 1+c$.
\end{proof}

\begin{lemma}\label{lem:D_P_pos}
$D(P)=L D(W)>0$.
\end{lemma}
\begin{proof}
Let $\lambda_1,\ldots,\lambda_b$ be the eigenvalues of
$W$, counted with multiplicities. Since
$J_L\mathbf{1}=L\mathbf{1}$ and $J_Lx=0$ for every
$x$ orthogonal to $\mathbf{1}$, the eigenvalues of $J_L$
are $L$ with multiplicity one and $0$ with multiplicity
$L-1$.

Since $P=W\otimes J_L$, its eigenvalues are obtained
by taking all pairwise products of the eigenvalues of
$W$ and $J_L$, counted with multiplicities.
Consequently, the eigenvalues of $P$ are
\begin{equation*}
 L\lambda_1,\ldots,L\lambda_b,\quad
 \underbrace{0,\ldots,0}_{b(L-1)\text{ times}}.
\end{equation*}
Thus
\begin{equation*}
 \norm{P_+}_p
 =\left(\sum_{\lambda_i>0}(L\lambda_i)^p\right)^{1/p}
 =L\left(\sum_{\lambda_i>0}\lambda_i^p\right)^{1/p}
 =L\norm{W_+}_p.
\end{equation*}
Similarly, $\norm{P_-}_p=L\norm{W_-}_p$. Therefore
\begin{equation*}
 D(P)=L\norm{W_+}_p-aL\norm{W_-}_p=L D(W).
\end{equation*}
Since $D(W)>0$, we obtain $D(P)=L D(W)>0$.
\end{proof}

There are $b$ original vertices and $L$ copies of each, so $n=bL$. Label these vertices $1,\ldots,n$. Recall that $A$ is the random adjacency matrix and $P_{uv}$ is the fixed probability that the pair $\{u,v\}$ is included. Set $Z=A-P$. For $u\ne v$,
\begin{equation*}
 Z_{uv}=
 \begin{cases}
  1-P_{uv}, &\text{if the edge }uv\text{ is included},\\
  -P_{uv}, &\text{if the edge }uv\text{ is absent}.
 \end{cases}
\end{equation*}

Consequently,
\begin{equation}\label{eq:edge_exp} 
 \mathbb{E}[Z_{uv}]
 =P_{uv}(1-P_{uv})+(1-P_{uv})(-P_{uv})=0.
\end{equation}
For each $u,v\in[n]$, the entry $Z_{uv}$ is the random
variable on $\Omega$ defined by
\begin{equation*}
Z_{uv}(H)=A_{uv}(H)-P_{uv}
\qquad (H\in\Omega).
\end{equation*}
Since $A$ and $P$ are symmetric matrices with zero
diagonal, we have
\begin{equation*}
Z_{uv}=Z_{vu}
\qquad\text{and}\qquad
Z_{uu}=0.
\end{equation*}
Moreover, the family
$\{Z_{uv}:1\leq u<v\leq n\}$ consists of independent
random variables, since the corresponding unordered
pairs are sampled independently and the entries of
$P$ are deterministic.

Fix a positive integer $s$, independently of $L$, such
that $2s\geq p$. We shall focus on the trace of $Z^{2s}$. Fix a starting
vertex $v_0$. By matrix multiplication,
\begin{equation*}
 (Z^{2s})_{v_0v_0}
 =\sum_{v_1,\ldots,v_{2s-1}=1}^{n}
 Z_{v_0v_1}Z_{v_1v_2}\cdots Z_{v_{2s-1}v_0}.
\end{equation*}
Summing over $v_0$ and using linearity of expectation gives
\begin{equation}\label{eq:exp_tr_walk} 
 \mathbb E[\tr(Z^{2s})]
 =\sum_{v_0,v_1,\ldots,v_{2s-1}=1}^{n}
 \mathbb E\!\left[Z_{v_0v_1}Z_{v_1v_2}\cdots Z_{v_{2s-1}v_0}\right].
\end{equation}
For each term in \eqref{eq:exp_tr_walk}, set $v_{2s}=v_0$ and consider
the closed sequence
\begin{equation*}
w=(v_0,v_1,\ldots,v_{2s-1},v_{2s}).
\end{equation*}
If $v_j=v_{j+1}$ for some $0\leq j<2s$, then the
corresponding product contains a diagonal entry of $Z$
and is therefore zero.

We may consequently restrict attention to closed walks
of length $2s$ in the complete graph on $[n]$.
These walks need not be walks in the sampled graph,
since an absent edge $\{u,v\}$ may still satisfy
$Z_{uv}=-P_{uv}\neq 0$.
\begin{lemma}\label{lem:walk_vert}
A nonzero term on the right-hand side of
\eqref{eq:exp_tr_walk} arises from a closed walk that
uses every distinct unoriented edge at least twice. The walk uses at
most $s$ distinct edges and at most $s+1$ distinct vertices.
\end{lemma}
\begin{proof} 
Fix a closed walk $w$ of length $2s$ in the complete graph
on $[n]$. Let $E_1$ be the set of distinct unordered edges
it traverses. For $e=\{u,v\}$ write $Z_e=Z_{uv}=Z_{vu}$, and
let $m_e$ be the number of times the walk traverses $e$, counting
both directions. Grouping repeated occurrences of the same entry,
the product becomes $\prod_{e\in E_1}Z_e^{m_e}$. The factors indexed by different edges
depend on independent edge choices. Therefore
\begin{equation*}
 \mathbb E\!\left[\prod_{e\in E_1}Z_e^{m_e}\right]
 =\prod_{e\in E_1}\mathbb E[Z_e^{m_e}].
\end{equation*}
If some edge $e$ occurs exactly once, then $m_e=1$, and by
\cref{eq:edge_exp}, its factor on the right is
$\mathbb E[Z_e]=0$. This makes the entire expectation zero. Thus a
nonzero expected contribution requires $m_e\ge2$ for every $e\in E_1$.

Counting all $2s$ steps according to the edge traversed gives
\begin{equation*}
2s=\sum_{e\in E_1}m_e\geq 2|E_1|.
\end{equation*}
Thus $|E_1|\leq s$.
Each vertex other than the starting vertex is first reached
along a previously unused edge. Hence the walk visits at most
$1+|E_1|\leq s+1$ distinct vertices.
\end{proof}

\begin{lemma}\label{lem:trace-moment}
The expected trace satisfies
\begin{equation*}
 \mathbb E[\tr(Z^{2s})]\le (2s)^{2s}n^{s+1}.
\end{equation*}
\end{lemma}
\begin{proof}
Fix a sequence of vertices $w=(v_0,v_1,\ldots,v_{2s})$ with
$v_{2s}=v_0$. Its term in the expansion of $\tr(Z^{2s})$ is the random
variable
\begin{equation*}
 T_w=Z_{v_0v_1}Z_{v_1v_2}\cdots Z_{v_{2s-1}v_0}.
\end{equation*}
The sequence $w$ is fixed. The randomness comes from the graph $H$
sampled in the construction.

For every outcome $H$, we have $A_{uv}(H)\in\{0,1\}$ and $Z_{uv}(H)=A_{uv}(H)-P_{uv}$ lies in $[-1,1]$. Consequently,
\begin{equation*}
 |T_w(H)|=\prod_{j=0}^{2s-1}|Z_{v_jv_{j+1}}(H)|\le1.
\end{equation*}
Averaging over all graph outcomes gives
 \begin{align}
 |\mathbb E[T_w]|
 &=\left|\sum_{H\in\Omega}\Pr(\{H\})\,T_w(H)\right|   \notag \\
 &\le\sum_{H\in\Omega}\Pr(\{H\})\,|T_w(H)|   \notag \\
 &\le\sum_{H\in\Omega}\Pr(\{H\})=1.  \label{eq:exp_T_w}
 \end{align}

A vertex identification pattern records which positions of the
sequence contain the same vertex. To produce it, label the first vertex
$1$, label the next previously unseen vertex $2$, and continue in order of
first appearance. Whenever a vertex reappears, reuse its label.

A word means an ordered list of integers. For a general closed walk
$v_0,v_1,\ldots,v_{2s}=v_0$, we record one label for each of
$v_0,\ldots,v_{2s-1}$. This gives $2s$ positions. Among these positions
there can be at most $2s$ distinct vertices. Since we assign consecutive
labels $1,2,3,\ldots$ as new vertices appear, every label belongs to
$\{1,2,\ldots,2s\}$. A particular word can use fewer labels.

Allowing any of $2s$ labels in each of $2s$ positions gives $(2s)^{2s}$
words. Every pattern has a unique word under our labeling rule, while
some words, such as one beginning with $2$, cannot arise. Hence the number of vertex identification patterns is at most $(2s)^{2s}$.

Let $\mathcal W$ be the set of closed walks $w$ of length
$2s$ for which $\mathbb E[T_w]\neq 0$, and let
$\mathcal P$ be the set of vertex identification patterns
occurring in $\mathcal W$.

Fix a pattern $\pi\in\mathcal P$ and let $r_\pi$ be the
number of distinct labels in $\pi$. By \Cref{lem:walk_vert},
\begin{equation*}
1\leq r_\pi\leq\min\{n,s+1\}.
\end{equation*}
Let $N_\pi$ denote the number of walks in $\mathcal W$
having pattern $\pi$.

There are $n$ choices for the actual vertex assigned to
label $1$, then $n-1$ choices for the vertex assigned to
label $2$, and so on. Once these $r_\pi$ distinct vertices
have been chosen, every position in the walk is determined.

Some of these assignments may yield a walk with zero
expected product. Consequently,
\begin{equation}\label{eq:walks-per-pattern} 
N_\pi
\leq n(n-1)\cdots(n-r_\pi+1)
\leq n^{r_\pi}
\leq n^{s+1},
\end{equation}
where the last inequality follows from $r_\pi\leq s+1$.
By linearity of expectation and omission of the terms
with zero expectation, we obtain

 \begin{align*}
 \mathbb E[\tr(Z^{2s})]
 &=\sum_{w\in\mathcal W}\mathbb E[T_w]\\
 &\le\sum_{w\in\mathcal W}|\mathbb E[T_w]|\le |\mathcal W|,
 \end{align*}
where the last inequality follows from \eqref{eq:exp_T_w}.
Since each walk in $\mathcal W$ has exactly one vertex
identification pattern, we have
 \begin{align*}
 |\mathcal W|
 &=\sum_{\pi\in\mathcal P}N_\pi
 \le\sum_{\pi\in\mathcal P}n^{s+1}
 =|\mathcal P|n^{s+1}
 \le(2s)^{2s}n^{s+1}.
 \end{align*}
Here we used \cref{eq:walks-per-pattern} and the fact that the number of
vertex identification patterns is at most $(2s)^{2s}$.
Therefore
$\mathbb E[\operatorname{tr}(Z^{2s})]
\leq (2s)^{2s}n^{s+1}$.
\end{proof}
For each fixed positive integer $L$, consider the random
variable
\begin{equation*}
X(H)=\operatorname{tr}\bigl(Z(H)^{2s}\bigr),
\qquad H\in\Omega.
\end{equation*}
By \cref{lem:trace-moment},
\begin{equation*}
\mathbb E[X]\leq (2s)^{2s}n^{s+1}.
\end{equation*}
Recall that $\mathbb E[X]$ is a weighted average of
the numbers $X(H)$, with weights $\Pr(\{H\})$.
Hence there exists a graph $H_L\in\Omega$ with
$\Pr(\{H_L\})>0$ such that
\begin{equation*}
X(H_L)\leq\mathbb E[X].
\end{equation*}
Indeed, if every graph of positive probability satisfied
$X(H)>\mathbb E[X]$, then their weighted average would
also exceed $\mathbb E[X]$, a contradiction.

For each $L$, fix one such graph $H_L$. For ease of
notation, write
\begin{equation*}
A=A(H_L)
\qquad\text{and}\qquad
Z=Z(H_L)=A-P,
\end{equation*}
suppressing the dependence of $A$, $P$ and $Z$ on $L$.
Thus
\begin{equation}\label{eq:realized-trace-moment} 
 \tr(Z^{2s})\le (2s)^{2s}n^{s+1}.
\end{equation}

\begin{lemma}\label{lem:schatten-bound}
For the above realization,
\begin{equation*}
 \norm{Z}_p\le n^{1/p-1/(2s)}\bigl(\tr(Z^{2s})\bigr)^{1/(2s)}
 \le 2s\,n^{1/2+1/p}.
\end{equation*}
\end{lemma}
\begin{proof}
Let $\lambda_1,\dots,\lambda_n$ be the eigenvalues of the real symmetric matrix $Z$. Then $\norm{Z}_p^p=\sum_i|\lambda_i|^p$ and $\tr(Z^{2s})=\sum_i|\lambda_i|^{2s}$. Since
$2s\ge p>0$, the number $2s/p$ is at least one. Thus $t\mapsto
t^{2s/p}$ is convex on $[0,\infty)$. Jensen's inequality applied to
$|\lambda_1|^p,\ldots,|\lambda_n|^p$ gives
\begin{equation*}
 \left(\frac1n\sum_{i=1}^{n}|\lambda_i|^p\right)^{2s/p}
 \le \frac1n\sum_{i=1}^{n}|\lambda_i|^{2s}.
\end{equation*}
Both sides are nonnegative. Taking the $2s$-th root gives
\begin{equation*}
 \left(\frac1n\sum_{i=1}^{n}|\lambda_i|^p\right)^{1/p}
 \le\left(\frac1n\sum_{i=1}^{n}|\lambda_i|^{2s}\right)^{1/(2s)}.
\end{equation*}
In other words,
\begin{equation*}
 n^{-1/p}\left(\sum_{i=1}^{n}|\lambda_i|^p\right)^{1/p}
 \le n^{-1/(2s)}\left(\sum_{i=1}^{n}|\lambda_i|^{2s}\right)^{1/(2s)}.
\end{equation*}
Therefore
\begin{equation}\label{eq:Z_p_lower}
 \norm{Z}_p\le n^{1/p-1/(2s)}\bigl(\tr(Z^{2s})\bigr)^{1/(2s)}.
\end{equation}
Since the left-hand side of \cref{eq:realized-trace-moment} is nonnegative,
taking the $2s$-th root in that inequality gives
\begin{equation*}
 \bigl(\tr(Z^{2s})\bigr)^{1/(2s)}\le 2s\,n^{(s+1)/(2s)}.
\end{equation*}
Using this in \eqref{eq:Z_p_lower} gives
$\norm{Z}_p\le 2s\,n^{1/2+1/p}$.
\end{proof}

Recall that $b$ is the order of the fixed matrix $W$
and $n=bL$. The exponent $p>2$ and the positive integer
$s$ satisfying $2s\geq p$ are fixed independently of $L$.
For each $L$, let $H_L$ be the graph selected immediately
before \eqref{eq:realized-trace-moment}. Applying \cref{lem:schatten-bound} to this realization gives
\begin{equation*}
 \norm{Z}_p\le 2s\,n^{1/2+1/p}
 = 2s\,b^{1/2+1/p}L^{1/2+1/p}.
\end{equation*}
Divide by $L>0$. Then
\begin{equation}\label{eq:scaled-schatten-bound} 
 0\le\frac{\norm{Z}_p}{L}
 \le\frac{2s\,b^{1/2+1/p}}{L^{(p-2)/(2p)}}.
\end{equation}
Since $p>2$, the right-hand side tends to zero as $L\to\infty$.
By the squeeze theorem,
\begin{equation}\label{eq:schatten-small-o} 
 \lim_{L\to\infty}\frac{\norm{Z}_p}{L}=0,
 \qquad\text{that is,}\qquad \norm{Z}_p=o(L).
\end{equation}

\begin{lemma}\label{lem:D_A_pos}
For all sufficiently large $L$, we have $D(A)>0$ for the selected realization.
\end{lemma}
\begin{proof}
Applying \eqref{eq:positive-part-lipschitz} with $X=A$ and $Y=P$ gives
$\norm{A_+}_p\ge\norm{P_+}_p-\norm{Z}_p$.
Applying \eqref{eq:negative-part-lipschitz} with $X=A$ and $Y=P$ gives
$\norm{A_-}_p\le\norm{P_-}_p+\norm{Z}_p$. Thus
$-a\norm{A_-}_p\ge-a(\norm{P_-}_p+\norm{Z}_p)$, and
\begin{align*}
 D(A)&=\norm{A_+}_p-a\norm{A_-}_p  \notag \\
 &\ge \norm{P_+}_p-\norm{Z}_p
        -a\bigl(\norm{P_-}_p+\norm{Z}_p\bigr) \\
 &=D(P)-(1+a)\norm{Z}_p.   
\end{align*}
Using \Cref{lem:D_P_pos} gives $D(A)\ge LD(W)-(1+a)\norm{Z}_p$.
Dividing by $L>0$ yields
\begin{equation*}
 \frac{D(A)}{L}\ge D(W)-(1+a)\frac{\norm{Z}_p}{L}.
\end{equation*}
Recall that $D(W)>0$ and $a>0$. Taking
\begin{equation*}
\varepsilon=\frac{D(W)}{2(1+a)}>0
\end{equation*}
in the definition of convergence in \cref{eq:schatten-small-o}, we obtain
a positive integer $L_0$ such that, for every $L\geq L_0$,
\begin{equation*}
\frac{\|Z\|_p}{L}
<\frac{D(W)}{2(1+a)}.
\end{equation*}
\\
By~\eqref{eq:scaled-schatten-bound}, one explicit choice is
\begin{equation*}
L_0=1+\left\lfloor
\left(
\frac{4s(1+a)b^{1/2+1/p}}{D(W)}
\right)^{2p/(p-2)}
\right\rfloor.
\end{equation*}
Indeed, for every integer $L\geq L_0$,
\begin{equation*}
(1+a)\frac{\|Z\|_p}{L}
\leq
\frac{2s(1+a)b^{1/2+1/p}}{L^{(p-2)/(2p)}}
<\frac{D(W)}{2}.
\end{equation*}
For such large $L$, the selected graph realization satisfies
\begin{equation*}
 D(A)\ge L\left(D(W)-\frac{D(W)}2\right)
       =\frac{LD(W)}2>0.\qedhere
\end{equation*}
\end{proof}

\begin{proof}[Conclusion of the proof of \cref{thm:partII}]
Fix an integer $L\geq L_0$ and let $H=H_L$ be the
graph selected immediately before \cref{eq:realized-trace-moment}, with adjacency
matrix $A$. Since $H$ has positive probability, \Cref{lem:prob_chi}
gives $\chi_v(H)\leq 1+c$. Thus
\begin{equation*}
0\leq\chi_v(H)-1\leq c.
\end{equation*}
By \Cref{lem:D_A_pos}, $D(A)>0$. Using the equivalence established
immediately after \eqref{eq:D_def}, together with $a^p=c^{p-1}$
and $p-1>0$, we obtain
 \begin{align}
 \mathcal{E}_p^+(H)&>a^p \mathcal{E}_p^-(H)=c^{p-1}\mathcal{E}_p^-(H)  \notag\\
         &\ge\bigl(\chi_v(H)-1\bigr)^{p-1}\mathcal{E}_p^-(H),   \label{eq:unweighted-counterexample-conclusion}
 \end{align}
which proves \eqref{eq:partII}.
\end{proof}

\section{Conclusion}\label{sec:conclusion}
Since $D(A)>0$, we have $A\neq 0$. Moreover, $A$ is
real symmetric with zero diagonal, so that
$\operatorname{tr}(A)=0$. Consequently, $A$ has both
positive and negative eigenvalues. In particular,
$\mathcal E_p^-(H)>0$.

Dividing \eqref{eq:unweighted-counterexample-conclusion} by $\mathcal E_p^-(H)$ and taking
the $(p-1)$-th root gives
\begin{equation*}
\chi_v(H)
<
1+\left(
\frac{\mathcal E_p^+(H)}{\mathcal E_p^-(H)}
\right)^{1/(p-1)}.
\end{equation*}
Thus $H$ is a counterexample to
\cite[Conjecture~6.3]{2025ElphickTangZhang}.

Furthermore, since $p$ is nonintegral, we have
$h=\lfloor p-1\rfloor+2=\lceil p\rceil>p$.
The order $n$ of the constructed graph $H$ satisfies
\begin{equation*}
n=2^{d-1}(2h)^mL\geq 2h>2p>p+1.
\end{equation*}
Hence $p<n-1$, consistently with
\cite[Theorem~3.1]{2026ElphickJayarajanKannan}.

In our construction, the exponent $p>2$ is fixed first,
and the order of the resulting graph depends on $p$.

\section*{Acknowledgements}
The authors acknowledge Dr. Shivaramakrishna Pragada for helpful discussions. Abhay Jayarajan acknowledges support from the DST INSPIRE Fellowship (IF220692). M.~Rajesh Kannan acknowledges financial support from ANRF-CRG, India (File No.\ CRG/2023/002747). 	

\section*{Declaration of Generative AI and AI-assisted technologies in the manuscript preparation process}

The counterexample and the proof was completely developed by ChatGPT (GPT-6 Astra, \\
OpenAI; accessed November 2026) after some useful discussions made with Dr. Shivaramakrishna Pragada. The authors carefully read the proof, rewrote it for clarity and human readability and independently verified all the mathematical contents. The authors are solely responsible for the correctness of the results presented in this paper.

\bibliographystyle{plain}
\bibliography{counter}
\vspace{2cm}

\affl{Clive Elphick}{clive.elphick@gmail.com}{School of Mathematics, University of Birmingham, Birmingham, UK}

\affl{Abhay Jayarajan}{ma23resch02001@iith.ac.in, abhayjayarajan@gmail.com}{ Department of Mathematics, Indian Institute of Technology Hyderabad, Kandi, Sangareddy 502284, India.}

\affl{M. Rajesh Kannan}{rajeshkannan@math.iith.ac.in, rajeshkannan1.m@gmail.com}{Department of Mathematics, Indian Institute of Technology Hyderabad, Sangareddy 502285, India}
\end{document}